\documentclass[11pt,a4paper,reqno]{amsart}
\usepackage[width=161mm,height=247mm,centering,headsep=13pt,headheight=22pt,footskip=18pt]{geometry}
\usepackage{amsmath,amssymb,amsthm}
\usepackage[T1]{fontenc}
\usepackage{lmodern}
\usepackage{microtype,etoolbox,fancyhdr}
\usepackage[table]{xcolor}
\definecolor{navy}{HTML}{153C64}
\definecolor{ink}{HTML}{122F49}
\definecolor{teal}{HTML}{006E70}
\definecolor{mist}{HTML}{EFF6FA}
\definecolor{pale}{HTML}{E3F2F0}
\definecolor{hairline}{HTML}{B0C8D6}
\definecolor{ochre}{HTML}{92461E}
\usepackage[colorlinks=true,linkcolor=navy,citecolor=ochre,urlcolor=teal,
  bookmarksnumbered=true,pdfdisplaydoctitle=true]{hyperref}
\hypersetup{pdfsubject={Character sums at prescribed endpoints. Optimal weights and nested exceptional sets},pdftitle={Large values of short and long character sums at prescribed endpoints (V8, revised)},
 pdfauthor={Zikang Dong, Shengbo Zhao, and Guang-Liang Zhou}}

\renewcommand{\headrule}{\hbox to\headwidth{\color{hairline}\leaders\hrule height .45pt\hfill}}
\fancypagestyle{revisedtitle}{%
  \fancyhf{}%
  \fancyhead[L]{\sffamily\small\bfseries\textcolor{teal}{}\enspace
    \textcolor{navy}{}}%
  \fancyhead[R]{\sffamily\small\textcolor{navy}{27 December 2026}}%
  \fancyfoot[C]{\small\bfseries\textcolor{teal}{\thepage}}%
}
\makeatletter
\patchcmd{\@maketitle}{\global\topskip42\p@}{\global\topskip22\p@}{}{}
\def\@settitle{\begingroup\centering\fontsize{17.5}{21}\selectfont
  \bfseries\color{navy}\@title\par\endgroup}
\def\@setauthors{\vskip10pt
  \begingroup\centering\color{ink}\normalsize\scshape
  \author@andify\authors\authors\par\endgroup
  \vskip10pt\hbox to\textwidth{\color{navy}\rule{.18\textwidth}{1.3pt}%
    \color{teal}\leaders\hrule height .55pt\hfill}}
\renewenvironment{abstract}{%
  \global\setbox\abstractbox=\vtop\bgroup
  \normalfont\small\leftskip=9pt\rightskip=9pt
  \noindent\textcolor{teal}{\bfseries Abstract.}\enspace\ignorespaces
}{\par\egroup}
\def\section{\@startsection{section}{1}\z@
  {1.1\linespacing\@plus.4\linespacing\@minus.2\linespacing}
  {.55\linespacing}{\normalfont\large\bfseries\color{navy}}}
\def\@secnumfont{\bfseries\color{teal}}
\def\subsection{\@startsection{subsection}{2}\z@
  {.75\linespacing\@plus.25\linespacing\@minus.1\linespacing}
  {-.55em}{\normalfont\bfseries\color{teal}}}
\def\tagform@#1{\maketag@@@{\normalfont\color{teal}(\ignorespaces#1\unskip\@@italiccorr)}}
\expandafter\patchcmd\csname\string\proof\endcsname
  {\itshape}{\itshape\color{navy}}{}{}
\makeatother

\newsavebox{\resultbox}
\newenvironment{mainresult}{%
  \par\addvspace{9pt}\noindent
  \begin{lrbox}{\resultbox}\begin{minipage}{\dimexpr\linewidth-22pt\relax}%
  \color{ink}%
  \setlength{\abovedisplayskip}{7pt}\setlength{\belowdisplayskip}{7pt}%
}{%
  \end{minipage}\end{lrbox}%
  \begingroup\setlength{\fboxsep}{0pt}%
  \colorbox{mist}{\hbox{{\color{teal}\vrule width 2pt}\hskip10pt
    \vbox{\vskip8pt\hbox{\usebox{\resultbox}}\vskip8pt}\hskip10pt}}%
  \endgroup\par\addvspace{9pt}\ignorespacesafterend}
\newtheoremstyle{principal}{0pt}{0pt}{\normalfont}{}{\bfseries\color{navy}}{.}{.5em}%
  {\thmname{#1}\thmnumber{ #2}\thmnote{\enspace\textcolor{teal}{\normalfont\bfseries #3}}}
\newtheoremstyle{auxiliary}{8pt}{8pt}{\itshape}{}{\bfseries\color{navy}}{.}{.5em}{}
\newtheoremstyle{consequence}{8pt}{8pt}{\itshape}{}{\bfseries\color{teal}}{.}{.5em}{}
\theoremstyle{principal}
\newtheorem{theorem}{Theorem}[section]
\theoremstyle{consequence}
\newtheorem{corollary}{Corollary}[theorem]
\theoremstyle{auxiliary}
\newtheorem{lemma}{Lemma}[section]
\theoremstyle{remark}
\newtheorem*{remark}{\textcolor{navy}{Remark}}
\numberwithin{equation}{section}
\allowdisplaybreaks[1]
\newcommand{\arx}[1]{\href{https://arxiv.org/abs/#1}{arXiv:#1}}
\newcommand{\doiurl}[1]{\href{https://doi.org/#1}{doi:#1}}

\newcommand{\Lcal}{\mathcal L}
\newcommand{\Sq}{\Delta_q^-(x)}
\newcommand{\ind}{\mathbf 1}
\newcommand{\E}{\mathbb E}
\newcommand{\Var}{\operatorname{Var}}
\newcommand{\avg}[1]{\left\langle #1\right\rangle^-_q}

\newcommand{\Dcal}{\mathcal D}
\newcommand{\Pcal}{\mathcal P}
\newcommand{\Scal}{\mathcal S}
\newcommand{\lp}{\log_+}
\newcommand{\Gcal}{\mathcal G}
\begin{document}
\title[Character sums at prescribed endpoints]{Large values of short and long character sums\\\textcolor{teal}{at prescribed endpoints}}
\author[Z. Dong]{Zikang Dong}
\address{(Zikang Dong) School of Mathematical Sciences, Soochow University, Suzhou, China}
\author[S. Zhao]{Shengbo Zhao}
\address{(Shengbo Zhao) School of Mathematical Sciences, Key Laboratory of Intelligent Computing and Applications (Tongji University), Ministry of Education, Tongji University, China}
\author[G.-L. Zhou]{Guang-Liang Zhou}
\address{(Guang-Liang Zhou) College of Science, Nanjing Forestry University, Nanjing, China}

\begin{abstract}
Let $q$ be prime, $2\le x\le q/2$ and $y=\min(x,q/x)$.
Suppose that $\log y/\sqrt{\log q\log_2q}\to\infty$.
For every sufficiently large $q$, some odd character has a sum up to
$x$ of modulus at least
$\sqrt x\exp\{(2.142126-o(1))\sqrt{\log q/\log_2q}\}$.
The coefficient in this lower bound increases to $2.473122\ldots$ when $\log y=o(\log q)$.
We determine the optimal weight under the integral constraints
obtained from a count of primitive lattice directions.
For $x=q^\theta$, $1/2\le\theta<1$ and $0\le\lambda<\theta$ fixed,
the coefficient on the larger scale
$\sqrt{\log q\log_3q/\log_2q}$ is at least
$\sqrt{2(\theta-\lambda)}+o(1)$ outside
$O(Q^{1-\lambda}\exp\{-\log Q/(\log_2 Q)^{2/3}\})$ primes in $[Q,2Q]$.
We give a uniform remainder for the second-order term and treat
the transition to shorter lengths. The second moment of a limiting
density gives an explicit correction to the pointwise smoothness
threshold. On average over primes, a quadratic expansion of the
normalized gain yields a further positive term in the cutoff.
At logarithmic dual lengths we prove a uniform Dickman bound
for each prime and a secondary term for almost all primes.
\end{abstract}
\maketitle
\thispagestyle{revisedtitle}
\vspace{-1.2em}

\section{Introduction}\label{sec:intro}
For an integer $q\ge3$ and real $x\ge0$, put
\[
 S(x,\chi)=\sum_{n\le x}\chi(n),\qquad
 \Delta_q(x)=\max_{\substack{\chi\bmod q\\\chi\ne\chi_0}}|S(x,\chi)|,\qquad
 \Delta_q^-(x)=\max_{\substack{\chi\bmod q\\\chi(-1)=-1}}|S(x,\chi)|,
\]
where $\chi_0$ is the principal character. Throughout, the endpoint $x$
is prescribed and the maximizing character may depend on $x$.

Write $\log_j$ for the $j$-fold iterated natural logarithm. Let
$P^+(n)$ be the largest prime factor of $n$, with $P^+(1)=1$, and put
\[
 \Psi(t,y)=\#\{1\le n\le t:P^+(n)\le y\},\qquad
 \Psi_q(t,y)=\#\{1\le n\le t:P^+(n)\le y,\ (n,q)=1\}
\]
for $t\ge0$ and $y\ge2$. Empty sums and counts are zero. The Dickman
function $\rho$ equals $1$ on $[0,1]$ and satisfies
$u\rho'(u)=-\rho(u-1)$ for $u>1$. We use
\[
 I(B)=\int_B^\infty\rho(u)\,du,\qquad
 d_q(t)=\max\{\log_2t-\log_3q,\log_3q\}\quad(t>1).
\]

\subsection*{Short sums}
Granville and Soundararajan \cite{GS} related large values of
$S(t,\chi)$ to the contribution of smooth integers.
For $\log t=(\log q)^\sigma$ with $0<\sigma<1/2$ fixed, Munsch
\cite[Corollary~1.2]{Munsch} obtained, for primes $q$,
\begin{equation}\label{eq:munsch}
 \Delta_q(t)\ge
 \Psi\left(t,\left(\frac{1}{2\sigma}+o(1)\right)\log q\right).
\end{equation}
Keeping the diagonal in the resonator's second moment increases this cutoff.

\begin{mainresult}
\begin{theorem}[Smooth cutoff for short sums]\label{thm:short}
Fix $0<a<1$. For primes $q\to\infty$ and $t\to\infty$ with
$\log t=o(\log q)$, we have
\begin{equation}\label{eq:short}
 \Delta_q(t)\ge (1-o(1))
 \Psi\left(t,\frac{a\log q\log_2q}{d_q(t)}\right).
\end{equation}
For general moduli replace $\Psi$ by $\Psi_q$. For each fixed
$0<\sigma_0\le1/2$ there is a $c>0$ such that, for all sufficiently
large primes $q$ and $(\log q)^{\sigma_0}\le\log t\le\sqrt{\log q}$,
\begin{equation}\label{eq:sigma}
 \Delta_q(t)\ge\Psi(t,c\log q\log_2q).
\end{equation}
\end{theorem}
\end{mainresult}

For fixed $0<\sigma<1/2$, the cutoff in \eqref{eq:sigma} exceeds
any fixed multiple of $\log q$ eventually. In \eqref{eq:short}
the factor $1-o(1)$ matters when the cutoff exceeds $t$.

For instance, consider the cutoff
\[
 y=\left(\tfrac14+o(1)\right)
 \frac{\log q\log_2q}{d_q(t)}
\]
in the statement of \cite[Theorem~1.1, preprint]{Munsch}. The
inequality $\Delta_q(t)\ge\Psi(t,y)$ cannot hold throughout the stated
range $\log q<t\le\exp(\sqrt{\log q})$. Indeed, for $t=2\log q$
we have $d_q(t)=\log_3q$ and $y/t\to\infty$. The inequality would
force equality in the triangle inequality for some nonprincipal
$\chi$. Since $\chi(1)=1$, this gives $\chi(n)=1$ for every $n\le t$.
By Heath-Brown \cite{HB}, for infinitely many primes $q$ at least
one of $2,3,5$ is a primitive root modulo $q$. For these primes the
character would be principal. The estimate in \cite[(3.10), p.~8,
preprint]{Munsch} has a relative loss. When $y/t\to\infty$,
decreasing $y$ by a fixed proportion leaves $\Psi(t,y)=\lfloor t\rfloor$
unchanged and cannot absorb this loss.
For \eqref{eq:sigma} we count products of distinct primes
and compare them directly with a smaller smooth count.

At logarithmic lengths we can measure the gain in the lower bound
itself.
\begin{corollary}\label{cor:short}
There is an absolute $c_0>0$ such that, for $q$ prime and
$t=(\log q)^B$ with $B>0$ fixed,
\begin{equation}\label{eq:fixed}
 \Delta_q(t)\ge \Psi(t,c_0\log q\log_2q)-O_B(t/\log_2q).
\end{equation}
For $B>1$ fixed we have
\begin{equation}\label{eq:rho}
 \frac{\Delta_q(t)}t\ge
 \rho(B)+\rho(B-1)\frac{\log_3q}{\log_2q}
 -O_B\left(\frac1{\log_2q}\right).
\end{equation}
For the same fixed $B>1$, uniformly for $1/4\le b\le1$,
\begin{equation}\label{eq:gain}
 \Delta_q(t)\ge
 \Psi\left(t,b\frac{\log q\log_2q}{\log_3q}\right)
 +\frac{t}{\log_2q}\{\rho(B-1)\log_4q-O_B(1)\}.
\end{equation}
\end{corollary}

The value $b=1/2+o(1)$ in \cite[Corollary~1.3]{Munsch}
falls in this interval for large $q$. For $0<B\le1$ the count
in \eqref{eq:fixed} is eventually $\lfloor t\rfloor$.

\subsection*{Dual lengths}
For $x=q/N$, the Fourier expansion of an odd character sum has
nonnegative weights $(1-\cos(2\pi h/N))/h$ after removal of the
Gauss sum. We use these weights first in a linear average and
then in a second moment.

\begin{mainresult}
\begin{theorem}[Dual lengths]\label{thm:dual}
Fix $0<a<\eta<1$ and $0<\sigma<1$. For all but
$O_{a,\eta,\sigma}(Q^\eta)$ primes $q\in[Q,2Q]$, we have
simultaneously for $3\le N\le\exp\{(\log q)^\sigma\}$
\begin{equation}\label{eq:dual}
 \Delta_q^-(q/N)\gg_{a,\eta,\sigma}
 \frac{\sqrt q}{N}\Psi\left(N,\frac{a\log q\log_2q}{d_q(N)}\right).
\end{equation}
If $0<\sigma<1/2$, there is an absolute $c>0$ such that every
sufficiently large prime $q$ satisfies, throughout the same range of $N$,
\begin{equation}\label{eq:point}
 \Delta_q^-(q/N)\gg_{\sigma}
 \frac{\sqrt q}{N}\Psi\left(N,\frac{c\log q\log_2q}{\log N}\right).
\end{equation}
\end{theorem}
\end{mainresult}

\begin{corollary}[Larger dual cutoffs]\label{cor:dualplus}
Fix $0<\eta<1$ and $0<\sigma_0\le1/2$. There is a constant
$c=c(\eta,\sigma_0)>0$ such that, for
$(\log q)^{\sigma_0}\le\log N\le\sqrt{\log q}$,
\begin{equation}\label{eq:dualsigma}
 \frac{N}{\sqrt q}\Delta_q^-(q/N)\ge
 \begin{cases}
 \Psi(N,c\log q)&\text{for all large primes }q,\\
 \Psi(N,c\log q\log_2q)&\text{outside }O_{\eta,\sigma_0}(Q^\eta)
       \text{ primes in }[Q,2Q].
 \end{cases}
\end{equation}
The exceptional set is independent of $N$.
\end{corollary}
For $\log N=(\log q)^\sigma$ with $0<\sigma<1$ fixed,
\eqref{eq:dual} alone gives a cutoff at least $(a/\sigma)\log q$,
since $d_q(N)=\sigma\log_2q-\log_3q$ for large $q$.
When $1/2<\sigma<1$, such a cutoff gives less than the mean square
bound $\Delta_q^-(q/N)\ge\sqrt{\lfloor q/N\rfloor}$. The latter follows
by orthogonality since two positive integers at most $q/N$ cannot sum
to $q$ when $N\ge3$. Indeed, for $y\asymp\log q$ and $1-\sigma<s<1/2$,
Rankin's bound gives
\[
 \Psi(N,y)\le N^s\prod_{p\le y}(1-p^{-s})^{-1}
 \le N^s\exp\{O_s(y^{1-s})\}=o(\sqrt N).
\]

\subsection*{Comparison with Hough}
Let $\log t=\log N=(\log q)^\sigma$ with $0<\sigma<1/2$ fixed. For
$1/2<s<1$ put
\[
 \kappa(s)=2^{-1/(1-s)}
 \left(\frac{\Gamma(1-1/(2s))\Gamma(2/s-1)}{\Gamma(3/(2s))}\right)^{s/(1-s)}.
\]
In Hough's two equations \cite[Theorem~1.2, preprint]{Hough} we use
the roots near $1-\sigma$. In a fixed compact neighbourhood of this
point in $(1/2,1)$, the logarithm of each right side is
$(1-s)\log_2q+O_\sigma(1)$ with derivative $-\log_2q+O_\sigma(1)$.
Thus each equation has a unique root there, $s=1-\sigma+O_\sigma(1/\log_2q)$.
For every prime the limiting cutoff coefficients are $\kappa(1-\sigma)$
and $\kappa(1-\sigma)/2$, respectively. The latter bound selects an
odd character since the cosine sum vanishes for even characters.
See the definition following (9) and the proof of Proposition~2.2
in the preprint \cite{Hough}.

The last column below gives the supremum of the limiting cutoff
coefficients in \eqref{eq:short} and \eqref{eq:dual} as $a\to1^-$,
allowing $\eta$ to vary. With $\eta$ fixed the dual supremum is
$\eta/\sigma$. All three columns use units of $\log q$.
\begin{center}
\small
\renewcommand{\arraystretch}{1.3}
\setlength{\tabcolsep}{12pt}
\begin{tabular}{crr>{\columncolor{pale}\color{teal}}r}
\rowcolor{navy}
\textcolor{white}{$\sigma$} & \textcolor{white}{Hough, short} &
\textcolor{white}{Hough, dual} & \textcolor{white}{General bounds}\\
\rowcolor{mist}
 & $\kappa(1-\sigma)$ & $\kappa(1-\sigma)/2$ & $1/\sigma$\\
$0.25$ & $0.8840$ & $0.4420$ & $4.0000$\\
\rowcolor{mist}
$0.40$ & $1.9679$ & $0.9839$ & $2.5000$\\
$0.45$ & $3.4786$ & $1.7393$ & $2.2222$\\
\rowcolor{mist}
$0.49$ & $14.1257$ & $7.0629$ & $2.0408$\\
\end{tabular}
\end{center}
For each fixed $\sigma$ in the table, \eqref{eq:sigma} and the
second line of \eqref{eq:dualsigma} gain a factor of order $\log_2q$
in the cutoff over the corresponding entries. Only the former
comparison holds for every prime. We make no comparison between
the unspecified constant in the first line of \eqref{eq:dualsigma}
and Hough's dual constant.

At $\sigma=1/2$ put $T=\log q$, $\ell=\log T$, so $\log N=\sqrt T$.
Decrease $c$ in \eqref{eq:dualsigma}, if necessary, so that
$c<1/(4e^2)$. Rankin's bound with exponent $1/2-1/\ell$ gives
\[
 \log\frac{\Psi(N,cT)}{\sqrt N}
 \le-\frac{\sqrt T}{\ell}+
 \log\prod_{p\le cT}(1-p^{-1/2+1/\ell})^{-1}
 =(-1+2e\sqrt c+o(1))\frac{\sqrt T}{\ell}.
\]
Indeed, partial summation with the prime number theorem gives
$(2e\sqrt c+o(1))\sqrt T/\ell$ for the sum over primes, and the
higher powers contribute $O_c(\ell)$. Thus the first line alone
gives $o(\sqrt N)$ on the right, below the mean square bound.
Theorem~\ref{cut} gives a larger pointwise cutoff for odd characters.

\subsection*{Logarithmic dual lengths}
Take $N=(\log q)^B$ with $B>0$ fixed. The two smoothness parameters
in Theorem~\ref{thm:dual} are now $a\log q\log_2q/\log_3q$ and
$(c/B)\log q$. In both cases $\log N/\log y\to B$, so that
\begin{equation}\label{eq:dualfixed}
 \frac{\sqrt q}N\Psi(N,y)=\{\rho(B)+o(1)\}\sqrt q
\end{equation}
by \cite[(3.1)]{BGGK}, using $\Psi(N,y)=\lfloor N\rfloor$ if $y\ge N$.
The full kernel gives a larger bound.

For fixed $B>0$, Bujold \cite[Theorem~1 and \S6.4, preprint]{Bujold}
proved that, apart from $O(Q^{1/10})$ primes $q\le Q$,
\[
 \Delta_q^-\left(\frac q{(\log q)^B}\right)
 \ge\frac{\sqrt q}{\pi}\{I(B)\log_2q-O_B(\log_3q)\}.
\]
Bujold's proof gives odd characters. He also considered varying $B$
and asked if the bound holds for every prime. We answer this for $2\le N\le q$.

\begin{mainresult}
\begin{theorem}[Uniform Dickman bounds]\label{thm:dickman}
For every sufficiently large prime $q$, uniformly in
$2\le N=(\log q)^B\le q$,
\begin{equation}\label{eq:all}
 \Delta_q^-(q/N)\ge
 \frac{\sqrt q}{\pi}\{I(B)\log_2q-O(1)\}.
\end{equation}
Fix $0<\eta<1$. Apart from $O_\eta(Q^\eta)$ primes $q\in[Q,2Q]$,
we have simultaneously for $2\le N=(\log q)^B\le q$
\begin{equation}\label{eq:second}
 \frac{\pi}{\sqrt q}\Delta_q^-(q/N)\ge
 I(B)\log_2q+\{I(B)+B\rho(B)\}\log_3q-O_\eta(1).
\end{equation}
\end{theorem}
\end{mainresult}

The coefficient of $\log_3 q$ in this lower bound is positive for
every fixed $B>0$. When $0<B\le1$, the right side of
\eqref{eq:second} simplifies to
$(e^\gamma-B)\log_2q+e^\gamma\log_3q-O_\eta(1)$, where $\gamma$
is Euler's constant. For varying $B$, \eqref{eq:all} is informative
in particular when $I(B)\log_2q\to\infty$. Its uniformity does not
imply a positive lower bound at every endpoint in the stated range.

The key difference from \eqref{eq:dualfixed} is the harmonic weight.
For $y\ge10$ and $N\ge2$, \cite[Lemmas~3.3 and 3.4(a)]{BGGK} give
\begin{equation}\label{eq:kernel}
 \sum_{P^+(h)\le y}\frac{1-\cos(2\pi h/N)}{h}
 =(\log y)I\left(\frac{\log N}{\log y}\right)+O(1).
\end{equation}
In Section~\ref{d:divisor} we choose divisor weights which change
this sum by $O(1)$. We may take $y$ of order $\log q$ for every
prime and of order $\log q\log_2 q$ for almost all primes. The
change in $\log y$ gives the second term in \eqref{eq:second}.

For example, $\rho(2)=1-\log 2$ and $I(2)=e^\gamma-3+2\log 2$.
At the two endpoints associated with $B=2$ we obtain
\[
 \begin{aligned}
 \frac{\Delta_q((\log q)^2)}{(\log q)^2}
 &\ge 1-\log 2+\frac{\log_3 q-O(1)}{\log_2 q},\\
 \frac{\pi}{\sqrt q}\Delta_q^-\left(\frac q{(\log q)^2}\right)
 &\ge (e^\gamma-3+2\log 2)\log_2 q-O(1).
 \end{aligned}
\]
For all but $O_\eta(Q^\eta)$ primes in $[Q,2Q]$ the second
line gains $(e^\gamma-1)\log_3q$ with an error $O_\eta(1)$.

\subsection*{Resonance on both sides of the square root}
We now consider odd characters throughout. For the remaining results
let $q$ be prime and $2\le x\le q/2$. On the long side $x\ge\sqrt q$
we allow real endpoints. On the short side $x<\sqrt q$ our estimates
are uniform for integer $x$. For nonintegral $x$ on the short side we take
the joint limit $q\to\infty$, $x\to\infty$. Put
\[
 \begin{gathered}
 y=\min(x,q/x),\qquad X=q/y,\qquad
 L_q(x)=\log\frac{\Sq}{\sqrt x},\\
 T=\log q,\qquad \ell=\log_2q,\qquad r=\log_3q,\qquad R=\sqrt{T/\ell},\\
 v=\log y,\qquad w=v/T,\qquad b=\tfrac12-w,\qquad
 \tau=v/\sqrt{T\ell}.
 \end{gathered}
\]
Thus $y=N$ and $X=x$ on the long side. Write
$\Lcal(u)=\sqrt{\log u\,\log_3u/\log_2u}$ for $u>e^e$
and $\Lcal(u)=0$ for $0<u\le e^e$.
The result of de la Bret\`eche and Tenenbaum
\cite[Th\'eor\`eme~1.6]{BT} implies, for each prime $q$ and
$\sqrt q<x<q$ with $q/x\to\infty$, that
\begin{equation}\label{eq:oldgal}
 \Delta_q(x)\ge\sqrt x
 \exp\{(\sqrt 2+o(1))\mathcal L(q/x)\}.
\end{equation}
For any fixed $0<\theta<1$ their theorem gives
\begin{equation}\label{eq:oldtheta}
 \Delta_q(q^\theta)\ge q^{\theta/2}
 \exp\{(\sqrt{2(1-\theta)}+o(1))\mathcal L(q)\}.
\end{equation}
We use a resonator on reduced fractions. In the second moment
the restriction to odd characters contributes a negative congruence.
At a fixed prime we separate a primitive lattice direction from its
common multiplier, choosing the point of separation for each solution.
On average we select fractions by their weight and count prime
divisors of the nonzero integers in the congruences.

\subsection*{The two coefficients}
For the pointwise bound, let $d=d(b)$ be the unique root in
$(0,1/2)$ of
\begin{equation}\label{root}
 J=(d+\tfrac12)A,\qquad
 J=\log\frac{d+b}{d^2}+(1+\sqrt2)\log2,\qquad
 A=\frac2d-\frac1{d+b}.
\end{equation}
Put $\mathcal B(b)=\sqrt{(1+2d)J}$. For the average over primes
in $[Q,2Q]$ put $u=XQ^{-\lambda}$, $0\le\lambda\le1$. Define for
$a\ge0$
\[
 \Phi(a)=\int_0^\infty\frac{e^{-2at}-1}{t(1+t)}\,dt,\qquad
 K=-\log\log 2-\int_{\log 2}^\infty
           \frac{8e^{-t}}{(1+2e^{-t})^2}\,\frac{dt}{t}.
\]
In particular $\Phi(0)=0$ and $K=-0.891598\ldots$.
In the following bounds $C_0$ is an absolute positive constant,
and $C_t,C_B,C_\theta$ may depend only on their subscripts.
These constants may increase from one occurrence to the next.

\begin{mainresult}
\begin{theorem}[A common exceptional set]\label{thm:gal}
For every sufficiently large $Q$ there are sets of primes
$\mathcal E_\lambda(Q)\subset[Q,2Q]$, decreasing by inclusion as
$\lambda$ increases from $0$ to $1$, with
\begin{equation}\label{eq:exception}
 |\mathcal E_\lambda(Q)|\ll Q^{1-\lambda}
   \exp\{-\log Q/(\log_2 Q)^{2/3}\}.
\end{equation}
Fix $t>0$ and put $z=\min(1,t/\sqrt2)$. For each prime
$q\in[Q,2Q]\setminus\mathcal E_\lambda(Q)$, uniformly in $\lambda$
and the endpoints satisfying
\begin{equation}\label{eq:range}
 v\ge t\sqrt{T\ell r},
\end{equation}
we have
\begin{equation}\label{eq:gal}
 \begin{split}
 L_q(x)\ge\max\Big\{&
 (\mathcal B(b)-o(1))R,\\
 &\sqrt2\,z\,\Lcal(u)
 \left(1-\log z+\frac{\Phi(-\log z)+K}{2r}-C_t\frac{(\log r)^2}{r^2}\right)\Big\}.
 \end{split}
\end{equation}
\end{theorem}
\end{mainresult}
For $t=\sqrt2$ and $\lambda=0$ the second entry in \eqref{eq:gal}
is $\sqrt2\,\Lcal(X)\{1+K/(2r)-C_0(\log r)^2/r^2\}$.
On the long side this includes, for fixed $0<\varepsilon<1/2$,
the range $\sqrt q\le x\le q\exp\{-(\log q)^{1/2+\varepsilon}\}$.

\begin{corollary}\label{cor:theta}
For fixed $1/2\le\theta<1$ and almost all primes $q$,
\[
 \log\frac{\Delta_q^-(q^\theta)}{q^{\theta/2}}
 \ge\sqrt{2\theta}\,\Lcal(q)
 \left(1+\frac{K}{2r}-C_\theta\frac{(\log r)^2}{r^2}\right).
\]
\end{corollary}
At $\theta=3/4$ this gives the coefficient $\sqrt{3/2}$, compared
with $1/\sqrt2$ in \eqref{eq:oldtheta}.

\begin{corollary}[Power saving in the exceptional set]\label{cor:power}
For $0\le\lambda\le1$ and every prime $q\in[Q,2Q]\setminus
\mathcal E_\lambda(Q)$, uniformly for
$\sqrt q\le x\le q\exp\{-\sqrt{2T\ell r}\}$,
\begin{equation}\label{eq:power}
 L_q(x)\ge\max\left\{(\mathcal B(b)-o(1))R,\,
 \sqrt2\,\Lcal(xQ^{-\lambda})\left(1+\frac K{2r}-C_0\frac{(\log r)^2}{r^2}\right)\right\}.
\end{equation}
For fixed $1/2\le\theta<1$ and $0\le\lambda<\theta$, the leading
coefficient of $\Lcal(q)$ in the lower bound \eqref{eq:power} at
$x=q^\theta$ is $\sqrt{2(\theta-\lambda)}$.
\end{corollary}
In particular, $\lambda=1/2$ gives
\[
 |\mathcal E_{1/2}(Q)|\ll\sqrt Q\exp\{-\log Q/(\log_2 Q)^{2/3}\}.
\]
For this choice of $\lambda$ the coefficient exceeds that in
\eqref{eq:oldtheta} precisely when $\theta>3/4$. At $\theta=3/4$
the coefficients agree and \eqref{eq:power} selects an odd character.
For $\lambda\ge\theta$ the argument $q^\theta Q^{-\lambda}$ is
bounded, so the pointwise term suffices. At $\lambda=1$ the
exceptional set is empty for all sufficiently large $Q$.

\begin{mainresult}
\begin{theorem}[Every prime]\label{thm:each}
If $\tau\to\infty$, then for every sufficiently large prime $q$,
uniformly in the prescribed endpoints,
\begin{equation}\label{pt}
 L_q(x)\ge(\mathcal B(b)-o(1))R .
\end{equation}
The function $\mathcal B$ is strictly increasing on $[0,1/2]$.
For each $b$ it is the maximum in \eqref{opt} over the profiles
satisfying \eqref{tail}.
\end{theorem}
\end{mainresult}
For $x=q^\theta$ we have $b=|\theta-1/2|$. The table gives lower
approximations to the coefficients in \eqref{pt}, and compares
them with Hough's dual bound \cite[Theorem~1.6, preprint]{Hough}
for fixed $1/2\le\theta<1$.
\begin{center}
\small\renewcommand{\arraystretch}{1.22}\setlength{\tabcolsep}{11pt}
\begin{tabular}{cc>{\columncolor{pale}\color{teal}}c}
\rowcolor{navy}
\textcolor{white}{$\theta$} & \textcolor{white}{Hough, dual $\sqrt{\theta/2}$}
 & \textcolor{white}{Theorem~\ref*{thm:each}}\\
$1/2$ & $0.500000$ & $2.142126$\\
\rowcolor{mist}
$3/4$ & $0.612372$ & $2.352570$\\
$9/10$ & $0.670820$ & $2.430021$\\
\rowcolor{mist}
$\theta\to1$ & \textemdash & $2.473122$
\end{tabular}
\end{center}
The last row assumes $\tau\to\infty$ and allows $v\le4\sqrt{T\ell r}$,
outside the range of the cited theorem. The optimality assertion
concerns only the stated variational problem. For fixed
$1/2<\theta<1$, \eqref{eq:oldtheta} has an extra factor $\sqrt r$
in the exponent for the unrestricted maximum.
When $\log(q/x)\sim cT/r$ on the long side with $c>0$ fixed,
\eqref{eq:oldgal} gives $(\sqrt{2c}+o(1))R$ in the exponent.
Theorem~\ref{thm:each} improves this bound even with odd parity for
\[
 0<c<\mathcal B(1/2)^2/2=3.0581679365\ldots .
\]
For results on quadratic sums with varying conductor see
\cite{DWWZ,DWWZZ}.

\subsection*{Variable lengths}
For $u>e^e$ put
\[
 \ell_u=\log_2u,\quad r_u=\log_3u,\quad
 D_u=\sqrt{2\log u\,\ell_u r_u},\quad
 \nu_u=\min(1,v/D_u),\quad a=\log_+(D_u/v),
\]
where $\log_+z=\max(\log z,0)$. Thus $a=-\log\nu_u$.

\begin{mainresult}
\begin{theorem}[Variable length and a correction term]\label{thm:variable}
For $x<\sqrt q$ we take integral $x$ or let $x\to\infty$ with $q$.
The sets in Theorem~\ref{thm:gal} may be chosen so that, for every
$0\le\lambda\le1$ and every prime $q\in[Q,2Q]\setminus\mathcal E_\lambda(Q)$,
uniformly for $\log u\ge 2\log Q/\sqrt{\log_2Q}$,
\begin{equation}\label{eq:variable}
 L_q(x)\ge(1-o(1))\sqrt2\,\nu_u(1-\log\nu_u)\Lcal(u).
\end{equation}
For each fixed $B>0$, if in addition $a\le r_u^B$, or equivalently
$v\ge D_u\exp(-r_u^B)$, we have uniformly
\begin{equation}\label{average}
 L_q(x)\ge\frac{\min(v,D_u)}{\ell_u}
 \left\{1+a+\frac{\Phi(a)+K}{2r_u}-C_B\frac{(\log r_u)^2}{r_u^2}\right\}.
\end{equation}
\end{theorem}
\end{mainresult}
At $\lambda=1$ we have $u\le1$, so the condition on $\log u$ is
never met. At $\lambda=0$ and $v=\sqrt T$, \eqref{average} gives
\[
 L_q(x)\ge\frac{\sqrt T}{\ell}
 \left\{\frac{r+\log r}2+1+\frac{\log2}2
         +\frac{K-\gamma-\log r}{2r}-C_0\frac{(\log r)^2}{r^2}\right\},
\]
with $\gamma$ Euler's constant. Indeed, integrating first against the
Laplace representation of $1/(1+t)$ gives
$\Phi(a)=-\int_0^\infty e^{-z}\log(1+2a/z)\,dz
=-\log(2a)-\gamma+O(1/a)$ as $a\to\infty$.
Here $\ell_u=\ell+O(T^{-1/2})$ and
$2a=r+\log r+\log2+O(T^{-1/2})$, so
$\log(2a)=\log r+O((\log r)/r)$.

\subsection*{The transition problem}
Let $e$ decrease continuously from $1$ to $0$ on $[0,\infty)$,
with $-e'$ positive and piecewise smooth, bounded above and away
from zero on compact intervals. We require finitely many pieces on each
such interval, with bounded one-sided derivatives on each piece.
Put $S(h)=\int_h^\infty e(z)\,dz$ and define the class $\mathcal A_b$
by $S(0)<\infty$ and
\begin{equation}\label{tail}
 S(h)\ge2S(h+1/2)\quad(h\ge0),\qquad
 2S(b)\le S(0)+1/2-b .
\end{equation}
Write $m(e(h))=1/|e'(h)|$, the density of the image of $dh$
under $e$. Define $\mathcal C(\tau)$ and $C>0$ by
\begin{equation}\label{curve}
 \mathcal C(\tau)=\sup_{e\in\mathcal A_{1/2}}\inf_{a\ge0}
 \left\{a\tau+\sqrt2\int_0^1 e^{-a/(1-t)}\sqrt{m(t)}\,dt\right\},
 \qquad C^2=\sum_{j\in\mathbb Z}\frac{2\cdot 2^{j/2}}{1+2^j}.
\end{equation}
\begin{mainresult}
\begin{theorem}[Every prime in the transition]\label{transition}
For $v=o(T)$, under the endpoint conventions above, we have uniformly
\[
 L_q(x)\ge (1-o(1))R\,\mathcal C(\tau).
\]
We have $\lim_{\tau\to\infty}\mathcal C(\tau)=\mathcal B(1/2)$.
As $\tau\downarrow0$, writing $s=2\log(1/\tau)$, we have
\[
 \mathcal C(\tau)=\tau\left\{\frac s2-\frac{\log s}2+1+\log C+o(1)\right\}.
\]
\end{theorem}
\end{mainresult}
The expansion as $\tau\downarrow0$ concerns $\mathcal C(\tau)$.
The lower bound for $L_q(x)$ has relative error $o(1)$.
We explain the distinction at the end of Section~\ref{passage}
and obtain a more precise bound in Section~\ref{critical} when
$s\to\infty$ and $s\le r^B$ for fixed $B>0$.

For a direct comparison take $e(h)=4^{-h}$, so $m(t)=1/(t\log4)$.
Put $J_0(a)=\int_1^\infty e^{-az}\,dz/z^2$.
The direct and dual coefficients of \cite[Theorem~1.5, preprint]{Hough}
at fixed $\tau>0$ are the minima of
$a\tau+J_0(a)$ and $a\tau+J_0(a)/\sqrt2$. This follows by integration
by parts, using $-J_0'(a)=\int_a^\infty e^{-z}dz/z$ and reading
the second integral in the dual expression as $\tau'$.
Substitute $t=1-1/z$ in \eqref{curve}. Since $2m(t)>1$, evaluation
at the finite minimizer for this profile shows that both earlier
coefficients are strictly smaller.

\subsection*{Critical smoothness thresholds}
Write $V=\sqrt{y/x}\,\Sq$, so $V=y\Delta_q^-(q/y)/\sqrt q$ on
the long side and $V=\Delta_q^-(y)$ on the short side. Put
\[
 \mu_2=\frac{16}{C^2}\sum_{j\in\mathbb Z}
               \frac{2^{j/2}}{(1+2^j)^3},
 \qquad 2\log C+\mu_2\approx 5.2043899864 .
\]
\begin{mainresult}
\begin{theorem}[Critical cutoffs]\label{cut}
Fix $B>0$. If $s=2\log(1/\tau)\to\infty$ with $s\le r^B$,
then at every sufficiently large prime
\begin{equation}\label{cutone}
 V\ge\Psi\left(y,\frac{C^2T\ell}{4s}
 \exp\left\{\frac{\log s-2\log C-\mu_2}{s}\right\}\right).
\end{equation}
Fix $0<\eta\le1$. For all sufficiently large $Q$ and every prime
$q\in[Q,2Q]$ outside $\mathcal E_{1-\eta}(Q)$, uniformly for
$\sqrt T\le v\le T/2$, we have
\begin{equation}\label{cuttwo}
 V\ge\Psi\!\left(y,\frac{\eta T\ell}{2}
 \left\{r-\log r+K-\gamma
 -\frac{\log r+\log(2\eta)+1}{r}
 +\frac38\frac{(\log r)^2}{r^2}\right\}\right).
\end{equation}
\end{theorem}
\end{mainresult}
In \eqref{cutone} one may add $\delta(\log s)/s^2$ to the exponent
for any fixed $0<\delta<\mu_2-1$. At $v=\sqrt T$ we have $s=r$.
With $s$ replaced by $r$ in the cutoff, both versions hold throughout
$\sqrt T\le v\le T/2$.

In \eqref{cuttwo} one may replace $3/8$ by any fixed $\xi<\kappa_*$, where
\[
 \kappa_*=\frac12-\int_0^1
 \frac{z(1-z)(3z+2)}{2(1+z)\log(2(1+z)/(1-z))}\,dz
 \approx 0.38643017 .
\]
Section~\ref{critical} proves $\mu_2>1$ and $\kappa_*>3/8$.
The two corrections after $K-\gamma$ in \eqref{cuttwo} have sum
asymptotic to $-(\log r)/r$.
Since $C^2/4>\pi/\log4$, the pointwise dual cutoff at
$v=\sqrt T$ gains a factor of order $\ell/r$ over
\eqref{eq:dualsigma}, while the average cutoff gains a factor of
order $r$. The first estimate also varies with the endpoint. For
example $v=\sqrt{T\ell/r}$ gives $s=\log r$. On the short side
\eqref{eq:sigma} gives a larger cutoff at $v=\sqrt T$ for the
unrestricted maximum, whereas \eqref{cutone} selects odd characters.

\subsection*{Plan of the proof}
Section~\ref{s:short} treats short sums. Sections~\ref{sec:fourier}
and~\ref{sec:dual} develop the first moment for odd characters.
Sections~\ref{d:divisor}--\ref{d:almost} prove Theorem~\ref{thm:dickman}.
We introduce a common second moment in Section~\ref{s:second} and
prove Corollary~\ref{cor:dualplus} in Section~\ref{s:dualsmooth}.
Sections~\ref{s:measure} and~\ref{lattice} isolate the main term
and count the unwanted congruences. We optimize the weights in
Sections~\ref{profiles} and~\ref{dual}, then prove
Theorems~\ref{thm:each} and~\ref{transition} in Section~\ref{passage}.
Section~\ref{avgsection} proves Theorems~\ref{thm:variable}
and~\ref{thm:gal} with their corollaries. In Section~\ref{critical}
we retain the dependence of the gain and the entropy on the same
normalizing factor to prove Theorem~\ref{cut}.

\section{Resonance for short character sums}\label{s:short}

We bound the principal character's contribution to Munsch's
first moment \cite[Section~3]{Munsch} using the diagonal in the
second moment of the resonator.

\begin{lemma}\label{s:moment}
Let $q\ge 3$ be an integer and let $r$ be completely multiplicative with $r(1)=1$.
Assume $0\le r(p)<1$ for all primes and $r(p)=0$ outside a finite
set of primes coprime to $q$. Then
\begin{equation}\label{s:shortmoment}
 \Delta_q(t)\ge \sum_{n\le t}r(n)
   -\frac{t}{\varphi(q)}\prod_{p:\,r(p)>0}\frac{1+r(p)}{1-r(p)}.
\end{equation}
\end{lemma}

\begin{proof}
The series $R(\chi)=\sum_{b\ge 1}r(b)\chi(b)$ converges absolutely.
Since all integers of positive weight are units modulo $q$, orthogonality
gives
\[
 A:=\sum_{\chi\bmod q}|R(\chi)|^2
 =\varphi(q)\sum_{b\equiv c\bmod q}r(b)r(c)
 \ge \varphi(q)\sum_{b\ge 1}r(b)^2.
\]
For each $n$ we also have
\[
 \sum_{\chi\bmod q}\chi(n)|R(\chi)|^2
 =\varphi(q)\sum_{nb\equiv c\bmod q}r(b)r(c)\ge r(n)A,
\]
by retaining the pairs $(b,nc)$ with $b\equiv c\bmod q$.
Summing over $n\le t$ and separating the principal character gives
\[
 A\sum_{n\le t}r(n)\le
 \sum_{\chi\bmod q}S(t,\chi)|R(\chi)|^2
 \le t\biggl(\sum_{b\ge 1}r(b)\biggr)^2+\Delta_q(t)A.
\]
Divide by $A$ and use
\[
 \frac{(\sum_{b\ge 1}r(b))^2}{\sum_{b\ge 1}r(b)^2}
 =\prod_{p:\,r(p)>0}\frac{1-r(p)^2}{(1-r(p))^2}
\]
to obtain \eqref{s:shortmoment}.
\end{proof}

We shall also use the estimate
\begin{equation}\label{eq:primeavg}
 \sum_{p\le w}\log\biggl(\frac{\log w}{\log p}\biggr)\ll \pi(w)
 \qquad (w\ge 3).
\end{equation}
For $p>\sqrt w$ each summand is at most $\log 2$, while the
smaller primes contribute $O(\pi(\sqrt w)\log_2 w)$ as $w\to\infty$.

\begin{proof}[Proof of \eqref{eq:short} in Theorem~\ref{thm:short}]
For $y=a\log q\log_2 q/d_q(t)$ take
\[
 r(p)=p^{-1/(\log t\,\log_3 q)}\quad(p\le y,\ p\nmid q),
 \qquad r(p)=0\quad\text{otherwise}.
\]
Every $y$-smooth integer $n\le t$ coprime to $q$ has weight at least
$e^{-1/\log_3 q}$. For $p\le y$ we have
\[
 \frac{1+r(p)}{1-r(p)}
 \le 1+\frac{2\log t\,\log_3 q}{\log p}
 \le \left(1+\frac{2\log t\,\log_3 q}{\log y}\right)
      \frac{\log y}{\log p},
\]
using $e^v-1\ge v$ for $v>0$. Thus \eqref{eq:primeavg} gives
\[
 \sum_{p\le y}\log\frac{1+r(p)}{1-r(p)}
 \le \pi(y)\left\{\log\left(1+\frac{2\log t\,\log_3 q}{\log y}\right)
        +O(1)\right\}
 \le (a+o(1))\log q .
\]
Indeed, $\log_3 q\le d_q(t)\le\log_2 q$ for large $q$, so
$\log y\sim\log_2 q$. The expression in braces is at most
$d_q(t)+\log_4 q+O(1)$, and the last inequality follows from the
prime number theorem.

Since $t=q^{o(1)}$ and $\varphi(q)=q^{1-o(1)}$, the principal
character costs at most $q^{a-1+o(1)}=o(1)$ in \eqref{s:shortmoment}.
The count of $y$-smooth integers coprime to $q$ includes $1$ and
equals $\Psi(t,y)$ for prime $q$, since $t<q$. This proves
\eqref{eq:short} and its general-modulus version.

\end{proof}

\begin{lemma}\label{lem:rank}
Fix $0<\sigma_0\le1/2$ and suppose that
$(\log q)^{\sigma_0}\le v=\log t\le\sqrt{\log q}$ and
$\log y=\log_2q+O(\log_3q)$. If $V>0$ satisfies
\begin{equation}\label{common}
 \log V\ge v-\frac{v\log v}{\log y}-C\frac v{\log y}
\end{equation}
with a fixed $C>0$, then $V\ge\Psi(t,ye^{-B_0})$ for a sufficiently
large constant $B_0=B_0(C,\sigma_0)$ and all sufficiently large $q$.
\end{lemma}
\begin{proof}
For fixed $B_0>0$ put $Y=ye^{-B_0}$ and
$\alpha=1-\log v/\log Y$. For all sufficiently large $q$ we have
$1/3\le\alpha\le1-\sigma_0/2$. Rankin's inequality yields
\[
 \log\Psi(t,Y)\le\alpha v+\log\prod_{p\le Y}(1-p^{-\alpha})^{-1}
 \le v-\frac{v\log v}{\log Y}+O_{\sigma_0}(v/\log Y).
\]
Indeed, the logarithm of the product is
$\ll\sum_{p\le Y}p^{-\alpha}\ll_{\sigma_0}Y^{1-\alpha}/\log Y$
by partial summation, and $Y^{1-\alpha}=v$. The implied constant is
independent of $B_0$. Since $\log v/\log Y\ge\sigma_0/2$,
\[
 \log\frac{V}{\Psi(t,Y)}
 \ge \left(\frac{B_0\sigma_0}2-C-O_{\sigma_0}(1)\right)
       \frac v{\log y}.
\]
Choose $B_0$ first and then take $q$ sufficiently large.
\end{proof}

\begin{proof}[Proof of \eqref{eq:sigma}]
Let $v=\log t$ and $y=c_0\log q\log_2 q$, with $c_0>0$ small enough
that $3^{\pi(y)}\le q^{1/2}$. In Lemma~\ref{s:moment} set
$r(p)=1/2$ for $p\le y$ and zero otherwise. Write
\[
 P=\pi(y)-\pi(y/2)\asymp\frac y{\log y},\qquad
 k=\left\lfloor\frac v{\log y}\right\rfloor .
\]
Here $k\to\infty$, $k=o(P)$, and $\log(P/k)=\log y-\log v+O(1)$.
Each product of $k$ distinct primes in $(y/2,y]$ is at most $t$.
Consequently
\[
 \Delta_q(t)\ge 2^{-k}\binom Pk-O(t/\sqrt q)
 \ge \tfrac12 (P/(2k))^k .
\]
Taking logarithms proves \eqref{common} for $V=\Delta_q(t)$, since
the rounding error $O(\log y)$ is $o(v/\log y)$. Apply
Lemma~\ref{lem:rank} and take $c=c_0e^{-B_0}$.
\end{proof}

\begin{proof}[Proof of Corollary~\ref{cor:short}]
Set $t=(\log q)^B$, $y=c_0\log q\log_2 q$ and take
$r(p)=\max(1-p/y,0)$. The logarithm of the product in
\eqref{s:shortmoment} is bounded by
\[
 \sum_{p\le y}\log(2y/p)
   =(\log 2)\pi(y)+\int_2^y\frac{\pi(v)}{v}\,dv
   \ll \frac{y}{\log y}.
\]
Choose $c_0>0$ independently of $B$ so that the product is at most
$q^{1/2}$. For $P^+(n)\le y$, each prime factor $p$ counted with
multiplicity contributes at most $p/y$ to the loss, so
\[
 1-r(n)\le\frac1y\sum_{p^j\mid n,\ j\ge1}p.
\]
It follows that
\[
 0\le \Psi(t,y)-\sum_{n\le t}r(n)
 \le \frac1y\sum_{p\le y}p\sum_{j\ge1}\left\lfloor\frac{t}{p^j}\right\rfloor
 \le \frac{t}{y}\sum_{p\le y}\frac{p}{p-1}
 \ll\frac{t}{\log y}.
\]
Together with the principal character bound $O(t/\sqrt q)$ this
proves \eqref{eq:fixed}.

Suppose now that $B>1$ and put $L=\log_2 q$. For $|\delta|\le 2\log L$
the parameter $BL/(L+\delta)$ stays in a compact subinterval of
$(1,\infty)$ for large $q$. The Dickman estimate \cite[(3.1)]{BGGK}
and Taylor's formula give, uniformly in this range,
\[
 \frac{\Psi(t,e^{L+\delta})}{t}
 =\rho\biggl(\frac{BL}{L+\delta}\biggr)+O_B(1/L)
 =\rho(B)+\rho(B-1)\frac{\delta}{L}+O_B(1/L).
\]
Indeed $\rho'(v)=-\rho(v-1)/v$ is locally Lipschitz for $v>1$,
and $(\log L)^2/L^2=o(1/L)$. With $\delta=\log L+\log c_0$,
\eqref{eq:fixed} yields \eqref{eq:rho}. Subtracting the expansion for
$\delta=\log L-\log_4 q+\log b$ from \eqref{eq:rho} gives
\eqref{eq:gain} uniformly for $1/4\le b\le 1$.
\end{proof}

\section{Fourier expansion and divisor correlations}\label{sec:fourier}

Let $q$ be an odd prime. For $N=q/x$ and $1\le H<q$ put
\[
 w_N(h)=\frac{1-\cos(2\pi h/N)}h,\qquad
 F_N(\chi)=\sum_{h\le H}w_N(h)\chi(h).
\]
The choice of $H$ will depend on the application.

\begin{lemma}\label{lem:polya}
For $0<x<q$ and $\chi(-1)=-1$ we have
\[
 S(x,\chi)=\frac{\tau(\chi)}{\pi i}\overline{F_N(\chi)}
       +O\left(1+\frac{q\log q}{H}\right),\qquad
 |\tau(\chi)|=\sqrt q .
\]
Moreover $0\le w_N(h)\le2/h$ for all $h\ge1$, and
$w_N(h)\ge 1/N$ for $N/6\le h\le N/2$.
\end{lemma}
\begin{proof}
Write $e(t)=\exp(2\pi it)$ and $\tau(\chi)=\sum_{a\bmod q}\chi(a)e(a/q)$.
Every odd character modulo the prime $q$ is primitive. P\'olya's expansion in the
form of \cite[\S3, display preceding (3.1)]{Harper} gives
\[
 S(x,\chi)=\frac{\tau(\chi)}{2\pi i}
 \sum_{1\le |h|\le H}\frac{\overline{\chi(h)}}h(1-e(-hx/q))
 +O\left(1+\frac{q\log q}{H}\right).
\]
The possible half-weight at an integer endpoint costs at most one.
Pair the terms with indices $h$ and $-h$ and use
$\overline{\chi(-h)}=-\overline{\chi(h)}$. On $[N/6,N/2]$ the numerator
of $w_N(h)$ is at least $1/2$.
\end{proof}

Let $\langle G\rangle_q^-=2(q-1)^{-1}\sum_{\chi(-1)=-1}G(\chi)$,
the average over the odd characters modulo $q$. For units $u,v$ modulo
$q$, orthogonality gives
\begin{equation}\label{eq:orth}
 \left\langle\chi(u)\overline{\chi(v)}\right\rangle_q^-
 =\mathbf 1_{q\mid u-v}-\mathbf 1_{q\mid u+v}.
\end{equation}
For a positive integer $D$ coprime to $q$ write $m=d(D)$, the number
of divisors of $D$, and define
\[
 R(\chi)=\sum_{b\mid D}\chi(b),\qquad
 r_D(h)=\begin{cases}d(D/h)/m,&h\mid D,\\0,&h\nmid D.\end{cases}
\]
In particular, if $D=\prod_{p\le y}p^{K_p-1}$ with $K_p\ge2$,
then for every $y$-smooth $h$,
\[
 r_D(h)=\prod_{p^k\parallel h}(1-k/K_p)_+,\qquad u_+=\max(u,0).
\]

\begin{lemma}\label{lem:collision}
Put
\[
 C_q=\sum_{\substack{b,c\mid D\\ b\ne c}}\mathbf 1_{q\mid b-c},
 \qquad E_q=\sum_{b,c\mid D}\sum_{h\le H}\frac2h\,\mathbf 1_{q\mid hb+c}.
\]
If $C_q+E_q\le m\xi$ for some $0\le\xi\le1/2$, then uniformly in $N$
\begin{equation}\label{eq:firstmom}
 \max_{\chi(-1)=-1}|F_N(\chi)|
 \ge\sum_{h\le H}r_D(h)w_N(h)-O(\xi\log(2H)).
\end{equation}
One may take $\xi=0$ if $(H+1)D<q$. If $D,H$ are fixed throughout
$[Q,2Q]$, with $P^+(D)<Q$ and $H<Q$, then
\begin{equation}\label{eq:sumcollision}
 \sum_{\substack{Q\le q\le2Q\\ q\ {\rm prime}}}\frac{C_q+E_q}{m}
 \ll m\log(2H)\frac{\log(2(H+1)D)}{\log Q}.
\end{equation}
\end{lemma}
\begin{proof}
In the expansion of $\langle |R|^2\rangle_q^-$ by \eqref{eq:orth},
the diagonal contributes $m$ and the negative terms are counted twice
in the $h=1$ part of $E_q$. Hence
\[
 \big|\langle |R|^2\rangle_q^- -m\big|\le C_q+E_q/2\le m\xi .
\]
For the first moment, retain the $m r_D(h)$ pairs with $hb=c$ in the
positive congruence. Since $0\le w_N(h)\le2/h$, we get
\[
 \langle F_N|R|^2\rangle_q^-
 \ge m\sum_{h\le H}r_D(h)w_N(h)-E_q.
\]
The left side is real by \eqref{eq:orth}. Divide by
$\langle |R|^2\rangle_q^-\ge m/2$. The quotient is at most
$\max_{\chi(-1)=-1}|F_N(\chi)|$. Since
\[
 \left|\frac{m}{\langle |R|^2\rangle_q^-}-1\right|\le2\xi,\qquad
 \frac{E_q}{\langle |R|^2\rangle_q^-}\le2\xi,\qquad
 \sum_{h\le H}r_D(h)w_N(h)\le2\sum_{h\le H}\frac1h,
\]
we obtain \eqref{eq:firstmom}.
If $(H+1)D<q$, both counts vanish.
For \eqref{eq:sumcollision} every nonzero $b-c$ and every $hb+c$
has at most $\log(2(H+1)D)/\log Q$ distinct prime divisors in
$[Q,2Q]$. Summing over the $m^2$ pairs of divisors and using
$\sum_{h\le H}1/h\ll\log(2H)$ proves the claim.
\end{proof}

\section{Smooth numbers at dual lengths}\label{sec:dual}

For $X\ge y\ge2$ write $\alpha(X,y)$ for the unique positive solution of
\[
 \sum_{p\le y}\frac{\log p}{p^{\alpha(X,y)}-1}=\log X .
\]
\begin{lemma}\label{lem:window}
Fix $\kappa>0$. Uniformly for all sufficiently large $T$ and
$y\ge(\log T)^{1+\kappa}$, we have
\[
 \Psi(T/2,y)-\Psi(T/4,y)\gg_\kappa\Psi(T,y).
\]
\end{lemma}
\begin{proof}
Write $u=\log T/\log y$. For bounded $u$, the Dickman estimate
\cite[(3.1)]{BGGK} and the identity $\Psi(t,y)=\lfloor t\rfloor$
for $t<y$ give, for $j=1,2,4$,
\[
 \Psi(T/j,y)=\frac Tj\{\rho(u)+O(1/\log y)\}+O(1).
\]
The implied constant may depend on the bound for $u$. On each
compact subinterval of $[0,\infty)$, $\rho$ is Lipschitz and
bounded away from zero, so the claim follows in this case.

For $u$ sufficiently large in terms of $\kappa$, we have $T/4\ge y$.
Put $\alpha_0=\kappa/(2+2\kappa)$. By the prime number theorem,
\[
 \sum_{p\le y}\frac{\log p}{p^{\alpha_0}-1}
 \gg y^{1-\alpha_0}\ge(\log T)^{1+\kappa/2},
\]
so the sum exceeds $\log(T/4)$ for large $T$. At exponent $2$
it is bounded. By monotonicity $\alpha_0<\alpha(T/4,y)<2$.
For $j=2,4$ the estimate of \cite[Theorem~3]{HT} gives
\[
 \frac{\Psi(jT/4,y)}{\Psi(T/4,y)}
 =j^{\alpha(T/4,y)}
 \left(1+O\left(\frac1u+\frac{\log y}{y}\right)\right).
\]
Thus the ratio for $j=2$ exceeds $1$ by a positive constant
depending only on $\kappa$, while the ratio for $j=4$ is bounded.
\end{proof}

\begin{proof}[Proof of Theorem~\ref{thm:dual}]
For $V\le N\le2V$ and $2\le y\le2V$, take
\[
 K_p=1+\left\lceil\frac{4\log(2V)}{\log p}\right\rceil,\qquad
 D=\prod_{p\le y}p^{K_p-1},\qquad m=d(D).
\]
For $h\le N$ with $P^+(h)\le y$ this choice gives
\[
 r_D(h)\ge1-\sum_{p^k\parallel h}\frac{k}{K_p}
   \ge1-\frac{\log h}{4\log(2V)}\ge\frac34.
\]
Since $w_N(h)\ge2/N$ for $N/4<h\le N/2$, whenever $H\ge N/2$ we have
\begin{equation}\label{eq:window}
 \sum_{h\le H}r_D(h)w_N(h)\ge
 \frac{3}{2N}\{\Psi(N/2,y)-\Psi(N/4,y)\}.
\end{equation}

For \eqref{eq:dual} take $H=\lfloor Q^{2/3}\rfloor$. Let $V$ run over the powers of two for which $[V,2V]$ meets the admissible range
of $N$ for at least one prime in $[Q,2Q]$. Choose
\[
 y=\min\left\{2V,\frac{a\log(2Q)\log_2(2Q)}{d_{2Q}(V)}\right\}.
\]
For large real $q$ the quotient $\log q\log_2q/d_q(t)$ increases
with $q$ and is nonincreasing in $t$. Indeed,
$\log q\log_2q/\log_3 q$ increases, whereas
$\log_2 t-\log_3 q$ decreases with $q$. Thus either $y\ge N$ or
$y\ge a\log q\log_2q/d_q(N)$.

If $V\le\log Q$, then $y=2V$ and
$\log m\ll\pi(2V)\log(2+\log(2V))=o(\log Q)$.
Otherwise $y\gg_a\log Q$ and $\log y\sim\log_2Q$ uniformly.
Using $K_p\le6\log(2V)/\log p$, \eqref{eq:primeavg} and the prime
number theorem, we obtain
\[
 \log m\le\pi(y)\{\log_2(2V)-\log_2 y+O(1)\}
 \le\pi(y)\{d_{2Q}(V)+O(1)\}\le(a+o(1))\log Q.
\]
In both cases
\[
 \log D\le5\pi(y)\log(2V)\ll(\log Q)^3,\qquad P^+(D)<Q.
\]
All choices are independent of the individual prime. With
$\xi=Q^{-(\eta-a)/3}$, \eqref{eq:sumcollision} excludes at most
$Q^{a+(\eta-a)/3+o(1)}$ primes for which $C_q+E_q>m\xi$ in a given
interval. There are $O(\log Q)$ intervals, and $a+(\eta-a)/3<\eta$.

For any remaining prime and admissible $N$ we have
$\log N\ll(\log Q)^\sigma=o(\log Q)$. Thus $N/2\le H$ and the
combined error from Lemmas~\ref{lem:collision} and~\ref{lem:polya},
after division by $\sqrt q$, is
\[
 \ll \xi\log(2H)+Q^{-1/6}\log Q=o(1/N).
\]
When $y\ge N$, the difference in \eqref{eq:window} equals
$\lfloor N/2\rfloor-\lfloor N/4\rfloor\gg N$ for $N\ge3$.
Otherwise $y\gg_a\log Q$ and
\[
 (\log N)^{(1+1/\sigma)/2}\le
 (\log(2Q))^{(1+\sigma)/2}=o(\log Q).
\]
As $(1+1/\sigma)/2>1$, Lemma~\ref{lem:window} bounds this difference
below by a constant times $\Psi(N,y)$. This proves \eqref{eq:dual}.

For \eqref{eq:point}, let $0<\sigma<1/2$ and take $V=N$,
$H=\lfloor q^{2/3}\rfloor$ and
\[
 y=\min\left\{N,\frac{c\log q\log_2 q}{\log N}\right\}.
\]
The second entry has logarithm at least $(1-\sigma)\log_2 q$
for large $q$. Consequently
\[
 \log D\le5\pi(y)\log(2N)
 \le5\pi\left(\frac{c\log q\log_2 q}{\log N}\right)\log(2N)
 \ll c\log q
\]
with an absolute implied constant. Fix $c>0$ small enough that
$D\le q^{1/4}$. Then $(H+1)D<q$, so \eqref{eq:firstmom} holds
with $\xi=0$. If $y<N$, then
\[
 y\ge c(\log N)^{1/\sigma-1}\log_2 q,
\]
and Lemma~\ref{lem:window} applies since $1/\sigma-1>1$.
For $y=N$ use the preceding integer count. The normalized Fourier
error is again $o(1/N)$, and \eqref{eq:window} gives the result.
\end{proof}

\section{A divisor resonator for the full Fourier sum}\label{d:divisor}

To keep the loss in the harmonic sum bounded, we give the smaller
primes larger exponents. For $y\ge10$ take
\begin{equation}\label{d:choice}
 K_p=1+\left\lfloor\sqrt{y/p}\right\rfloor\quad(p\le y),\qquad
 D=\prod_{p\le y}p^{K_p-1},\qquad m=d(D)=\prod_{p\le y}K_p.
\end{equation}

\begin{lemma}\label{d:cost}
With the choice \eqref{d:choice}, we have
\begin{equation}\label{d:bounds}
 \log D\ll y,\qquad \log m\ll\frac{y}{\log y},\qquad
 \sum_{P^+(h)\le y}\frac{1-r_D(h)}{h}\ll 1
\end{equation}
with absolute implied constants.
\end{lemma}
\begin{proof}
Since $\log K_p\le K_p-1\le\sqrt{y/p}$, Chebyshev's estimates
and partial summation give
\[
 \log D\le\sqrt y\sum_{p\le y}\frac{\log p}{\sqrt p}\ll y,\qquad
 \log m\le\sqrt y\sum_{p\le y}\frac1{\sqrt p}\ll\frac{y}{\log y}.
\]
For $y$-smooth $h$ the product formula for $r_D$ gives
\[
 1-r_D(h)\le\sum_{p\le y}\frac1{K_p}\sum_{j\ge1}\mathbf 1_{p^j\mid h}.
\]
If $h\nmid D$, one prime alone contributes at least one.
Summing first over the multiples of $p^j$ and using Mertens' theorem,
we obtain
\[
 \sum_{P^+(h)\le y}\frac{1-r_D(h)}h
 \le \prod_{p\le y}(1-1/p)^{-1}
       \sum_{p\le y}\frac{1}{K_p(p-1)}
 \ll\frac{\log y}{\sqrt y}\sum_{p\le y}\frac1{\sqrt p}\ll1.
\]
\end{proof}

\begin{lemma}\label{d:kernel}
Uniformly for $y\ge10$, $N\ge2$ and $H\ge2$,
\begin{equation}\label{d:weighted}
 \sum_{h\le H}r_D(h)w_N(h)
 =(\log y)I\left(\frac{\log N}{\log y}\right)
 +O\left(1+\frac{(\log y)^2}{\log H}\right).
\end{equation}
For $H\ge D$ the error is $O(1)$.
\end{lemma}
\begin{proof}
For $N\ge2$ we have $-1/N\in[-1/2,0)$. Taking real parts in
\cite[Lemma~3.4(a)]{BGGK} at this point gives
\[
 \sum_{P^+(h)\le y} w_N(h)
 =\sum_{\substack{h>N\\P^+(h)\le y}}\frac1h+O(1).
\]
By \cite[Lemma~3.3]{BGGK}, the sum on the right is
\[
 (\log y)\int_{\log N/\log y}^\infty \rho(u)\,du+O(1),
\]
as follows by subtracting the estimate at $N$ from its limit at
infinity. Both estimates are uniform, proving \eqref{eq:kernel}.

Since $0\le w_N(h)\le 2/h$, inserting $r_D(h)$ costs $O(1)$
by \eqref{d:bounds}. Only divisors of $D$ remain. If $H<D$,
the omitted terms contribute at most
\[
 \frac{2}{\log H}\sum_{P^+(h)\le y}\frac{\log h}{h}
 =\frac{2}{\log H}\prod_{p\le y}(1-1/p)^{-1}
      \sum_{p\le y}\frac{\log p}{p-1}
 \ll\frac{(\log y)^2}{\log H}.
\]
\end{proof}

\section{The Dickman bound for each prime}\label{d:each}

To compare the two choices of $y$, write
\[
 f_N(v)=vI\left(\frac{\log N}{v}\right)\qquad(v>0).
\]
With $t=(\log N)/v$ we have
\[
 f_N'(v)=I(t)+t\rho(t)=I\bigl((t-1)_+\bigr).
\]
Indeed, $t\rho(t)=\int_{t-1}^t\rho(u)\,du$ for $t\ge1$ by
the Dickman equation, and $\rho(t)=1$ for $0\le t\le1$.
Thus $f_N'$ is nondecreasing and lies in $[0,e^\gamma]$ for
every $N\ge2$. In particular, $f_N$ is convex.

\begin{proof}[Proof of \eqref{eq:all} in Theorem~\ref{thm:dickman}]
Take $H=\lfloor q^{2/3}\rfloor$ and $y=c\log q$ in \eqref{d:choice}.
By \eqref{d:bounds} we may fix $c>0$ small enough that $D\le q^{1/4}$.
For all sufficiently large primes $q$ this gives
\begin{equation}\label{d:separation}
 H\ge D,\qquad (H+1)D<q.
\end{equation}
For $a,b\mid D$ and $1\le h\le H$ we have $0<ha+b\le(H+1)D<q$.
Thus only the equalities $ha=b$ contribute in \eqref{eq:orth}.
There are $m r_D(h)$ such pairs, and taking $h=1$ gives
$\langle |R|^2\rangle_q^-=m$. Hence
\begin{equation}\label{d:exact}
 \frac{\langle F_N|R|^2\rangle_q^-}{\langle |R|^2\rangle_q^-}
 =\sum_{h\le H}r_D(h)w_N(h)
 \le\max_{\chi(-1)=-1}|F_N(\chi)|.
\end{equation}
By \eqref{d:separation}, \eqref{d:exact} and
Lemmas~\ref{d:kernel} and~\ref{lem:polya},
\[
 \frac{\pi}{\sqrt q}\Delta_q^-(q/N)\ge f_N(\log y)-O(1),
\]
where the normalized Fourier error is $O(q^{-1/6}\log q)$.
Write $L=\log_2 q$. Since $\log y=L+\log c$ and $N=(\log q)^B$,
the bound on $f_N'$ gives
\[
 f_N(\log y)=f_N(L)+O(1)=L I(B)+O(1)
\]
uniformly for $2\le N\le q$.
\end{proof}

\section{The secondary term for almost all primes}\label{d:almost}

\begin{proof}[Proof of \eqref{eq:second} in Theorem~\ref{thm:dickman}]
Fix $0<\eta<1$. For all primes $q\in[Q,2Q]$ take
\[
 H=\lfloor Q^{2/3}\rfloor,\qquad y=c_\eta\log Q\log_2 Q.
\]
Choose $c_\eta>0$ small enough that \eqref{d:bounds} gives
$m\le Q^{\eta/3}$. Since $P^+(D)\le y<Q$ and
$\log D\ll_\eta\log Q\log_2 Q$, \eqref{eq:sumcollision} yields
\[
 \sum_{\substack{Q\le q\le 2Q\\ q\ {\rm prime}}}\frac{C_q+E_q}{m}
 \ll_\eta m(\log Q)\log_2 Q.
\]
The number of primes for which $C_q+E_q>m/(\log Q)^2$ is
\[
 \ll_\eta Q^{\eta/3}(\log Q)^3\log_2 Q\ll_\eta Q^\eta.
\]
This exceptional set is independent of $N$.

For each remaining prime, \eqref{eq:firstmom} of
Lemma~\ref{lem:collision} and Lemmas~\ref{d:kernel}
and~\ref{lem:polya} give
\begin{equation}\label{d:average}
 \frac{\pi}{\sqrt q}\Delta_q^-(q/N)\ge f_N(\log y)-O(1).
\end{equation}
The errors from the congruences and both truncations are
\[
 \ll\frac{\log(2H)}{(\log Q)^2}+\frac{(\log y)^2}{\log H}
     +Q^{-1/6}\log Q=o(1)
\]
uniformly in $N$. For $L=\log_2 q$ and $N=(\log q)^B$,
convexity gives
\[
 f_N(\log y)\ge f_N(L)+(\log y-L)f_N'(L)
 =L I(B)+(\log y-L)\{I(B)+B\rho(B)\}.
\]
Now $\log y-L=\log_3 q+\log c_\eta+o(1)$ uniformly on $[Q,2Q]$.
Since $0\le f_N'(L)\le e^\gamma$, \eqref{d:average} proves
\eqref{eq:second} simultaneously for $2\le N\le q$.
\end{proof}

Here $\log D\ge\sum_{p\le y}\log p\sim y$, so $D>2Q$ for large $Q$.
The average in \eqref{eq:sumcollision} replaces \eqref{d:separation}
at this larger cutoff.

\section{The second moment for rational resonators}\label{s:second}
From now on $y=\min(x,q/x)$ as in the introduction, and $q$ is
an odd prime. We treat both sides of $\sqrt q$ with one quotient.
In a fraction $a/b$, the denominator $b$ is local to the fraction
and is independent of the parameter $\tfrac12-w$.
Use $H_0=\lfloor q/2\rfloor$ pointwise and
$H_0=\lfloor Q/2\rfloor$ for the prime average. Put
$F(\chi)=\sum_{h\le H_0}b_h\chi(h)$, where
\[
 b_h=\begin{cases}
 y^{-1}\ind_{h\le y},&x<\sqrt q,\\
 (1-\cos(2\pi h/y))/h,&x\ge\sqrt q .
 \end{cases}
\]
On the short side $S(x,\chi)=\sum_{n\le x}\chi(n)=xF(\chi)$.
For odd characters on the long side apply Lemma~\ref{lem:polya}
with $N=y$ and $H=H_0$. In either case
\begin{equation}\label{kernel}
 0\le b_h\ll\frac1{\max(h,y)},\qquad
 \frac{\Sq}{\sqrt x}\ge \frac{\sqrt y}{\pi}\max_{\chi(-1)=-1}|F(\chi)|
                         -O(\log q/q^{1/4}).
\end{equation}
For a finite set $\Scal$ of reduced positive fractions $z=a/b$
with $(ab,q)=1$ put $\chi(z)=\chi(a)\overline{\chi(b)}$. Take $f(z)>0$ and
$W\ge\sum_{\Scal}f(z)^2$. For $z'=c/d$, write $z/z'=A'/B'$
in lowest terms. Define
\begin{align*}
 C_q&=\sum_{z\ne z'}f(z)f(z')\ind_{ad\equiv bc\bmod q},\\
 E_q&=\sum_{z,z'}f(z)f(z')\sum_{h,k\le H_0}b_h b_k
                          \ind_{adh+bck\equiv0\bmod q},\\
 \Dcal&=\sum_{z,z'}f(z)f(z')\sum_{A'h=B'k} b_h b_k ,
\end{align*}
with $h,k\le H_0$ understood. These counts replace the first-moment
counts of Section~\ref{sec:fourier}. Let $E_q^*$ denote $E_q$ with
$b_hb_k$ replaced by $4/(hk)$, so $E_q\le E_q^*$ independently
of the endpoint. Put $\mathcal R(\chi)=\sum_{z\in\Scal}f(z)\chi(z)$.
By \eqref{eq:orth} and positivity of the two kernels,
\begin{equation}\label{mom}
 \avg{|\mathcal R|^2}\le W+C_q,\qquad
 \avg{|\mathcal R F|^2}\ge\Dcal-E_q .
\end{equation}
The second inequality retains all equalities $A'h=B'k$ in the
positive congruence. If $\Dcal>E_q$ then $\avg{|\mathcal R|^2}>0$,
and taking the quotient gives
\begin{equation}\label{quotient}
 \max_{\chi(-1)=-1}|F(\chi)|^2\ge
                    \frac{\Dcal-E_q}{W+C_q}.
\end{equation}
Suppose $M=\max(A',B')\le y/20$ and put $m=\min(A',B')$.
Take $h=B's,\ k=A's$ with $y/(3M)\le s\le y/(2M)$.
There are $\gg y/M$ integers in this interval since its length is
$y/(6M)\ge20/6$. Both frequencies are at most $y/2\le H_0$, with
the larger at least $y/3$ and the smaller at least $ym/(3M)$.
Using $1-\cos(2\pi t)\ge8t^2$ for $0\le t\le1/2$ in the long case,
we obtain $b_hb_k\gg m/(My^2)$ for either kernel. Hence
\begin{equation}\label{diag}
 \sum_{\substack{h,k\le H_0\\ A'h=B'k}}b_h b_k
 \gg \frac{m}{yM^2}
 =\frac{e^{-3|\log(A'/B')|/2}}{y\sqrt{A'B'}} .
\end{equation}

\begin{lemma}\label{lem:bad}
Suppose $H_0,\mathcal S,f$ are fixed throughout $[Q,2Q]$, $H_0<Q$,
and the numerators and denominators are units at every prime in
this interval. Suppose also that the logarithms of all numerators
and denominators are $O((\log Q)^2)$. If $|\mathcal S|\le Z$, then
\begin{equation}\label{sumbad}
 \sum_q C_q\ll ZW\log Q,\qquad
 \sum_q E_q^*\ll ZW(\log Q)^3,
\end{equation}
where the sums run over primes in $[Q,2Q]$.
\end{lemma}
\begin{proof}
The integers $ad-bc$ with $z\ne z'$ and $adh+bck$ are nonzero.
Each has absolute value at most $\exp\{O((\log Q)^2)\}$ and hence
$O(\log Q)$ distinct prime divisors in $[Q,2Q]$. Sum first over $q$
and use $(\sum_{z\in\mathcal S}f(z))^2\le ZW$ and
$(\sum_{h\le H_0}1/h)^2\ll(\log Q)^2$.
\end{proof}

\section{Smooth cutoffs below the critical length}\label{s:dualsmooth}
\begin{proof}[Proof of Corollary~\ref{cor:dualplus}]
Here $y=N=q/x$ and $Y$ denotes the prime cutoff.
Take $\mathcal S$ to be all divisors of $\prod_{p\le Y}p$ with weight one,
so $W=|\mathcal S|=2^{\pi(Y)}$. First take $Y=c_0\log q$ with
$\prod_{p\le Y}p\le q^{1/4}$ and $H_0=\lfloor q/2\rfloor$. Then
$C_q=0$. If $q\mid zh+z'k$, one of $h,k$ is at least $q^{3/4}/2$.
Fixing the other frequency determines at most one such frequency
since $H_0<q$. Hence
\[
 E_q\ll W^2 q^{-3/4}\log q=o(W/N)
\]
by $W,N=q^{o(1)}$.

For the prime average take $H_0=\lfloor Q/2\rfloor$,
$Y=c_0\log Q\log_2Q$ with $W\le Q^{\eta/3}$. Since
$\log\max\mathcal S\ll Y$, \eqref{sumbad} applies with $Z=W$.
So $C_q+E_q^*\le WQ^{-\eta/3}$ outside
$O(WQ^{\eta/3}(\log Q)^3)=O(Q^\eta)$ primes, independently of $N$.
Thus $C_q=o(W)$ and $E_q=o(W/N)$ here as well.

In either case $\mathcal D\gg W/N$ by $z=z'$ in \eqref{diag}, so
$E_q=o(\mathcal D)$ and the error in \eqref{kernel} is negligible. Now $v=\log N$
satisfies the hypotheses of
Lemma~\ref{lem:rank} with $t=N$. Set
\[
 P=\pi(Y)-\pi(Y/2),\qquad k=\left\lfloor\frac{\log(N/20)}{\log Y}\right\rfloor.
\]
Then $k\to\infty$, $k=o(P)$ and $\log(P/k)=\log Y-\log v+O(1)$.
Choose disjoint sets of $k$ primes from $(Y/2,Y]$ with respective products
$A,B$. Each ordered choice gives exactly $W2^{-2k}$ pairs with
$z/z'=A/B$, since each remaining prime occurs in both divisors or
neither. We have $M=\max(A,B)\le Y^k\le N/20$ and $\min(A,B)/M\ge2^{-k}$, so
\eqref{diag} gives
\[
 \frac{N\mathcal D}{W}\gg\binom Pk\binom{P-k}k\,2^{-3k}Y^{-k}.
\]
With $V=N\Delta_q^-(q/N)/\sqrt q$, using $\binom nk\ge(n/k)^k$
in \eqref{kernel} and \eqref{quotient} gives
\begin{align*}
 \log V&\ge v/2+k\{\log(P/k)-\tfrac12\log Y-O(1)\}-O(1)\\
 &\ge v-\frac{v\log v}{\log Y}-O(v/\log Y+\log Y).
\end{align*}
As $\log Y=o(v/\log Y)$, Lemma~\ref{lem:rank} proves both claims.
For $q\in[Q,2Q]$ one has $\log Q\log_2 Q\ge\tfrac12\log q\log_2q$
eventually. Taking the smaller of the two resulting constants gives
a single $c$ in \eqref{eq:dualsigma}.
\end{proof}

For fixed $\log N=(\log q)^\sigma$, $0<\sigma\le1/2$, expanding
$1/\log Y$ in \eqref{common} for $Y\asymp\log q\log_2q$ shows that
\[
 \log V\ge (1-\sigma)\log N+
 \sigma\log N\,\frac{\log_3q}{\log_2q}
 -O_{\sigma,\eta}\left(\frac{\log N}{\log_2q}\right)
\]
for $V=\Delta_q(N)$ at every prime and $V=N\Delta_q^-(q/N)/\sqrt q$
outside the indicated exceptional set. For fixed $B>0$, Rankin's
inequality as in Lemma~\ref{lem:rank} gives
$\log\Psi(N,B\log q)\le(1-\sigma)\log N+O_{\sigma,B}(\log N/\log_2q)$.

\section{A product measure on pairs of fractions}\label{s:measure}
Start with all $z=\prod_{p\in\Pcal}p^{e_p}$, $e_p\in\{-1,0,1\}$, for
a finite set of primes below $q$. Use
$f(z)=\prod f_p^{|e_p|}$ and $W=\prod(1+2f_p^2)$, even after
discarding some fractions. For $0<\nu_p\le1$ define
\[
 \Gcal=\sum_{z,z'} \frac{f(z)f(z')}{\sqrt{A'B'}}
                   \prod_p \nu_p^{|e_p-e'_p|}.
\]
This sum is over all pairs before any restriction on the support.
The factor $1/\sqrt{A'B'}$ is the normalized gcd kernel after
clearing a common denominator, as in \cite[Lemma~2.3]{DW}.
Normalize by $\Gcal$ to obtain a probability measure. Different
primes are independent with local normalizer
$B_p=1+2f_p^2+4\nu_pf_p/\sqrt p+2\nu_p^2f_p^2/p$.
Enumeration of the nine pairs gives
\begin{align}
 \Pr(p\mid a)&=(f_p^2+\nu_pf_p/\sqrt p+\nu_p^2f_p^2/p)/B_p,
       \label{marginal}\\
 \E v_p(A')&=(2\nu_pf_p/\sqrt p+2\nu_p^2f_p^2/p)/B_p .\label{diff}
\end{align}
The other three components have the same marginal, as does $B'$
in \eqref{diff}. Put $j_p=\nu_p f_p/\sqrt p$, $J=\sum j_p$,
$k_p=|e_p-e'_p|$. For $f_p=o(1)$ uniformly,
\begin{equation}\label{expansion}
 \log(\Gcal/W)=4J+O\left(\sum j_p(f_p^2+f_p/\sqrt p)\right),
 \quad \E k_p=4j_p\{1+O(f_p^2+f_p/\sqrt p)\}.
\end{equation}
For the variance bound we need only $j_p\le1$. As
$k_p=v_p(A')+v_p(B')\le2$, \eqref{diff} gives
$\E k_p^2\le2\E k_p\le8j_p(1+j_p)$. Independence therefore yields
$\Var(\sum u_p k_p)\ll\sum u_p^2j_p$ for real $u_p$.
The same bound holds with $k_p$ replaced by $v_p(A')$ or $v_p(B')$.
On any event $\mathcal T$ where $z,z'\in\Scal$ and $M\le y/20$,
\eqref{diag} implies
\begin{equation}\label{transfer}
 \frac{y\Dcal}W\gg\frac{\Gcal}W
 \E\left[\ind_{\mathcal T}
 \exp\left\{\sum_p k_p\log(1/\nu_p)-\tfrac32|\log(A'/B')|\right\}\right].
\end{equation}
We retain the full gain from removing the factors $\nu_p$, including
their dependence on $p$.

\section{Counting the unwanted congruences}\label{lattice}
We use the coordinate $t_p=1-\ell/\log p$ for primes $T<p\le T^{K_0}$,
where $K_0>1$ is fixed. A nonnegative density $m$ in this coordinate
will specify the logarithmic size of the components. For clarity
we give the counting argument with a shrinking error. This is needed
for the first assertion of Theorem~\ref{cut}.

\subsection*{The support}
Let $m$ be supported in $[0,1-1/K_0]$ and put
\[
 A=\int m(t)\,dt,\qquad B=\int t m(t)\,dt.
\]
We assume $A>1$ in the counting lemma. Let $t(z)$ be the increasing quantile
for the measure $m(t)\,dt$ of total mass $A$, with mass parameter
$0<z<A$. Define
\[
 D(G)=\int_0^G t(z)\,dz,\qquad
 P(H)=\int_{A-H}^A (1-t(z))\,dz=H-B+D(A-H).
\]
Thus $D(A)=B$ and $P$ is increasing and $1$-Lipschitz.
Use the weights
\begin{equation}\label{weight}
 f_p=\frac{R(1-t_p)}{\sqrt{2p}}\sqrt{m(t_p)}
\end{equation}
at primes where $m(t_p)>0$. Since $1-t_p=\ell/\log p$,
a constant density recovers weights proportional to
$1/(\sqrt p\log p)$, as in \cite{Sound}.
For a fixed density we take $m$ positive and piecewise smooth on
a compact subinterval of $(0,1)$, and zero elsewhere. We assume
finitely many pieces, each of bounded variation on its closure
with positive one-sided values at the endpoints. We also allow
the varying density of Section~\ref{critical}. In this case
$s=2\log(1/\tau)\to\infty$, $s\le r^{B_0}$ for fixed $B_0$,
$m(t)\asymp 1/t$ on $[s^{-5},8\log s/s]$ and $A\ll\log s$.
Its total variation is $O(s^5)$ by the smooth periodic factor
in Section~\ref{dual}. For the fixed case take $s=r$ in the
mesh below. Enlarge $K_0$ if necessary.

Divide the support into disjoint intervals $I$ of length and mass
at most $s^{-9}$, cutting also at discontinuities. This requires
$O(s^9\log s)$ intervals by taking the union of the two partitions.
We measure the height of $n$ by $(\log n)/T$.
Keep $a$ if it is a squarefree product of the
chosen primes and, for each interval,
\begin{equation}\label{support}
 \left|\frac1T\sum_{p\mid a,\ t_p\in I}\log p
                 -\tfrac12\int_I m(t)\,dt\right|\le s^{-20}.
\end{equation}
Take $\Scal$ to be the reduced fractions with both components kept.
For each of $a,b,c,d$ the probability of retention is $1-o(1)$
uniformly in the tilts. Indeed, partial summation gives
\begin{equation}\label{pnt}
 \sum_{p}\frac{F(t_p)}p
       =\int\frac{F(t)}{1-t}\,dt+O_J(\ell^{-J})
\end{equation}
for any fixed $J>0$ and the functions here with supremum and total
variation bounded by a fixed power of $r$. This follows from the
classical prime number theorem with error $O(xe^{-c\sqrt{\log x}})$,
using $\log p=\ell/(1-t_p)$. Interval restrictions are allowed.
Now $\max_p f_p^2\ll s^5/\ell$ and $\min_p(f_p\sqrt p)\gg R$. By
\eqref{marginal}, \eqref{weight} and \eqref{pnt}, the expectation
in \eqref{support} differs from its target by $O(s^5/\ell)=o(s^{-20})$.
By independence the variance on each interval is $O_{K_0}(\ell/T)$,
since each prime contributes at most $K_0\ell/T$ and the mean is bounded.
Chebyshev's inequality with tolerance $s^{-20}/2$, followed by a union
bound over the four components and all intervals, gives a probability of
discarding either fraction of at most $O_{K_0}(s^{49}\log s\,\ell/T)=o(1)$.

\subsection*{Counting products}
Write $\delta=s^{-7}$ and allow $O(\delta)$ errors in exponents
of $q$. Both $ad$ and $bc$ have height $A+O(\delta)$. At a common cut between intervals let $G$ be
the mass to the left of the cut, $H=A-G$. Factor
\[
 ad=X_1X_2,\qquad bc=Y_1Y_2,
\]
where the first factors use primes to the left. Their heights are
$G+O(\delta)$, and the others have height $H+O(\delta)$.
The weights satisfy
\begin{equation}\label{cost}
 f(z)f(z')=q^{-B+O(\delta)},\qquad
 \#\{X_1\},\ \#\{Y_1\}\le q^{D(G)+O(\delta)}.
\end{equation}
To see this, extend $f$ to the products by $f(p^j)=f_p^j$ for $j=0,1,2$ and multiplicativity.
Since $\log f_p^{-2}/\log p=t_p+O_{K_0}(r/\ell)$, we have, uniformly
in the cut,
\[
 \frac{\log(f(X_1)^{-2})}{T}
 =D(G)+O_{K_0}\big(As^{-9}+s^{-11}\log s+Ar/\ell\big)
 =D(G)+o(\delta).
\]
The three errors come from varying $t_p$ within each interval,
summing the tolerances in \eqref{support} over $O(s^9\log s)$
intervals and approximating the logarithmic weight, respectively.
Applying the same estimate to all four components gives the first
equality in \eqref{cost}. The counting bound follows from
\[
 \sum_{n}f(n)^2=\prod_p(1+f_p^2+f_p^4)\le\exp(O(T\log s/\ell)),
\]
where the sum is over the extended support. Here
$\sum f_p^2\ll AT/\ell$ by \eqref{pnt}, and
$Ar/\ell=o(\delta)$.

We will also need a reciprocal sum. If $l$ divides some possible
$Y_2$ and $(\log l)/T\ge a_0-O(\delta)$ for $0\le a_0\le H$, then
\begin{equation}\label{rsave}
 \sum_{\text{distinct such }l}\frac1l\le q^{-P(a_0)+O(\delta)}.
\end{equation}
Indeed, counting prime factors with multiplicity, we have
\[
 \frac{\log(l f(l)^2)}T
  =\frac1T\sum_{p^j\parallel l}j(1-t_p)\log p+O(\delta).
\]
In each interval their total height is at most its mass plus
$2s^{-20}$. The smallest possible cost of mass $a_0$ is obtained by
using the largest $t$ first, giving $P(a_0)$. More explicitly,
rounding $t$ inside each interval costs $O(As^{-9})$ and removing
excess mass costs $O(s^{-11}\log s)$. The Lipschitz bound for $P$
covers the remaining height error. Summing against $f(l)^2$
proves \eqref{rsave}.

\begin{lemma}[A cut chosen for each solution]\label{adaptive}
Suppose there is a positive $\gamma$ with $\gamma/\delta\to\infty$
such that, for $b_*=\tfrac12-w$,
\begin{align}
 D(G+\tfrac12)-2D(G)&\ge\gamma &&(0\le G\le A-\tfrac12),
                 \label{double}\\
 B+w-2D(A-b_*)&\ge\gamma .\label{endpoint}
\end{align}
Then $C_q+yE_q\ll q^{-\gamma+O(\delta)}=o(1)$.
\end{lemma}
\begin{proof}
In $E_q$ take a dyadic block $h\asymp U$, $k\asymp V$, with $U\le h<2U$, $V\le k<2V$ and $U\ge V$
by symmetry. Write
\[
 U=q^{u+d_*},\qquad V=q^{u-d_*},\qquad 0\le d_*\le1/2.
\]
The factor $yb_hb_k$ is
$\ll q^{-u-\max(d_*,|u-w|)}$, by \eqref{kernel}. For $C_q$ use the
same proof with $h=k=U=V=1$, weight one and the minus sign, excluding
$ad=bc$. In this case the frequency penalty after $-u$ is zero.
At a cut as above put
\[
 m'=X_2h,\qquad n'=Y_2k,\qquad g=(m',n'),\qquad
 m_0=m'/g,\quad n_0=n'/g .
\]
All factors are units modulo $q$. We have
$X_1m_0\pm Y_1n_0\equiv0\bmod q$ with a nonzero left side over
the integers.

Move the cut from the empty prefix to the full prefix, stopping the
first time $m_0 n_0\le q$. The product need not decrease at every
step. Each step divides $m',n'$ by factors of height $O(\delta)$
so the new primitive product is at least the old primitive product
divided by the product of the two removed factors, since the new
gcd divides the old one. Thus at a first crossing after the initial
cut, $m_0 n_0=q^{1+O(\delta)}$. If the initial cut works,
$\max(m_0,n_0)\ge q/2$ by the nonzero congruence, while the
other coordinate is at least one. Thus the same estimate holds.
Consequently at every stopping cut
\begin{equation}\label{gheight}
 \frac{\log g}T=H+u-\tfrac12+O(\delta).
\end{equation}

As $m_0/n_0=q^{2d_*+O(\delta)}$, for fixed $X_1,Y_1$ the pairs $(m_0,n_0)$ lie in a box of side
bounds $q^{1/2+d_*+O(\delta)}$ and $q^{1/2-d_*+O(\delta)}$.
Two distinct primitive pairs have nonzero determinant divisible
by $q$. More generally, in a box $0<m\le M,0<n\le N$ the number
of such directions is $O(1+MN/q)$. To see this, order by slope and sum the
areas of the disjoint triangles with the origin and consecutive
vectors as vertices. Each area is at least $q/2$ and the triangles
lie inside the box. Hence there are $q^{O(\delta)}$ choices here.

To count the multipliers we use the smooth part of the common divisor.
Write $l=(g,Y_2)$. Since $g\mid Y_2k$ and $(g/l,Y_2/l)=1$,
we have $g/l\mid k$. Now \eqref{gheight} and $k<2V$ give
$(\log l)/T\ge H-1/2+d_*-O(\delta)$. Apply \eqref{rsave}, dropping
the nonnegative $d_*$, to get
\[
 \#\{g\}\le\sum_l\left\lfloor q^{H+u-1/2+O(\delta)}/l\right\rfloor
 \le q^{H+u-1/2-P((H-1/2)_+)+O(\delta)}.
\]
For a fixed direction and multiplier the integers $adh$ and $bck$
are determined once $X_1,Y_1$ are fixed. The divisor bound for
$\tau_3$ gives $\exp(O(T\log s/\ell))$ factorizations since all integers
are $q^{O(\log s)}$. It is immaterial if this counts extra solutions.

Multiplying these estimates and \eqref{cost}, we obtain the exponent
\begin{equation}\label{latticeexp}
 2D(G)-B+H-\tfrac12-P((H-\tfrac12)_+)
               -\max(d_*,|u-w|)+O(\delta)
\end{equation}
for this part of $yE_q$. If $H\ge1/2$, the expression before the frequency penalty simplifies to $2D(G)-D(G+1/2)$, giving
the required saving by \eqref{double}. This covers $C_q$ too,
because then $u=0$ implies $H\ge1/2-O(\delta)$ and no penalty
is needed. Lipschitz continuity absorbs the endpoint error.

If $H\le1/2$, \eqref{gheight} gives $u\ge1/2-H-O(\delta)$.
Thus the penalty is at least $(b_*-H)_+-O(\delta)$. For
$b_*\le H\le1/2$ the function $2D(A-H)-B+H-1/2$ is convex,
as $D$ is convex. Its endpoint values are at most $-\gamma$
by \eqref{endpoint} and \eqref{double}. Below $b_*$ subtraction
of $b_*-H$ gives a nondecreasing function of $H$, since $D$ is
$1$-Lipschitz. This completes the estimate for all stopping cuts.

Finally, if there was no crossing, then $hk/(h,k)^2>q$.
Fix $ad,bc$ and sum over $g=(h,k)$. For contributing $g$, $UV/(qg^2)>1/4$ and the
direction bound is $O(UV/(qg^2))$, so their sum is $O(UV/q)$.
Complete products have at most $q^{2B+O(\delta)}$ choices by
\eqref{cost}, with $q^{O(\delta)}$ factorizations. After weighting,
the exponent is at most
\[
 B+u-\max(d_*,|u-w|)-1+O(\delta)\le B+w-1+O(\delta).
\]
Since $D(A-b_*)\ge B-b_*$, \eqref{endpoint} gives $B\le1-w-\gamma$.
There are $O(T^2s^9\log s)$ blocks and cuts, absorbed in $q^{O(\delta)}$.
This proves the lemma.
\end{proof}

\section{The sharp coefficient for the tail constraints}\label{profiles}
We first solve the variational problem independently of the
arithmetic application. For each $b\in[0,1/2]$ we claim
\begin{equation}\label{opt}
 \max_{e\in\mathcal A_b}\sqrt2\int_0^\infty\sqrt{-e'(h)}\,dh
 =\mathcal B(b).
\end{equation}
The value of the objective is also $\sqrt2\int_0^1\sqrt{m(t)}\,dt$.

\subsection*{The parameter}
Denote the difference $J-(d+1/2)A$ in \eqref{root} by $U(d,b)$.
Since $J_d=-A$, for $0<d<1/2$ we have
\[
 U_b=\frac{b-1/2}{(d+b)^2},\qquad
 U_d=\frac{2(1/2-d)}{d^2}+\frac{d+2b-1/2}{(d+b)^2}
 \ge\frac{1/2-d}{d^2}>0 .
\]
Moreover $U(0+,b)=-\infty$ and
$U(1/2,b)\ge U(1/2,1/2)=(3+\sqrt2)\log2-3>0$.
Thus the root exists, is unique in this interval and depends smoothly
on $b$. Along it
\[
 \frac{d}{db}\mathcal B(b)^2=\frac{1+2d}{d+b}>0 .
\]
For the numerical values in Section~1 one can use bisection.
For $b=0,1/4,2/5,1/2$, respectively, the lower endpoints of
bracketing intervals of width $10^{-10}$ for $d$ are
\[
 0.2362779551,\qquad 0.4199398632,\qquad
 0.4478483714,\qquad 0.4520184861 .
\]
Here and in the table the evaluations may be certified by reducing
logarithm arguments to $[1,2]$ by powers of two, then using
$\log x=2\sum_{j\ge0}((x-1)/(x+1))^{2j+1}/(2j+1)$ with
$24$ terms and a geometric tail.

\subsection*{A supporting function}
In this section put $\rho=\sqrt2$, $H=b+1/\rho-d$. Define a continuous
positive function $P$ by
\begin{equation}\label{bestprofile}
 \begin{aligned}
 P(h)&=d+|h-b| &&(0\le h\le H),\\
 P(h)&=1/\rho+(2-\rho)(h-H) &&(H\le h\le H+1/2),\\
 P(h+1/2)&=\rho P(h) &&(h\ge H).
 \end{aligned}
\end{equation}
Direct integration gives
$\int_0^\infty P^{-2}=A$ and $\int_0^\infty P^{-1}=J$.
Indeed, the parts on $[H,\infty)$ are respectively
$\rho$ and $\log 2/(2-\rho)^2$, by geometric summation.
Write $k_z(h)=2(h-z-1/2)_+-(h-z)_+$, where $t_+=\max(t,0)$.
The changes of slope in \eqref{bestprofile} give the identity
\begin{equation}\label{majorant}
 P(h)=d+\tfrac12 + |h-b|-\tfrac12
       +(\rho-1)\sum_{n\ge0}\rho^n k_{H+n/2}(h).
\end{equation}
For example, the jump at $H$ is $1-\rho$ and the jump at
$H+n/2$, $n\ge1$, is $(\rho-1)(2-\rho)\rho^{n-1}$.

For $e\in\mathcal A_b$ the density $f=-e'$ has integral one, and
$S(z)=\int_0^\infty(h-z)_+f(h)\,dh$. Hence
\[
 \int k_z f=2S(z+1/2)-S(z)\le0,\qquad
 \int (|h-b|-1/2) f(h)\,dh=2S(b)-S(0)+b-1/2\le0 .
\]
Since $|k_z(h)|\le(h-z)_+$ and $S(H+n/2)\le2^{-n}S(H)$,
the series in \eqref{majorant} can be integrated absolutely.
Thus $\int Pf\le d+1/2$, and Cauchy's inequality yields
\[
 2\left(\int_0^\infty\sqrt f\right)^2
 \le 2\int Pf\int P^{-1}\le(1+2d)J .
\]

\subsection*{Attainment and all intermediate constraints}
Take $f=P^{-2}/A$, $e(h)=\int_h^\infty f(t)\,dt$.
For $h\ge H$ we have $e(h+1/2)=e(h)/2$ and $S(h+1/2)=S(h)/2$.
Consequently each integral against $k_{H+n/2}$ vanishes.
As $\int Pf=J/A=d+1/2$, the other constraint is an equality too,
\begin{equation}\label{contact}
 2S(b)=S(0)+1/2-b .
\end{equation}
It remains to check $F(h)=S(h)-2S(h+1/2)\ge0$ on $[0,H]$.
The sign of $F''(h)$ is the sign of $P(h+1/2)-\rho P(h)$.
On $[b,H]$ this difference decreases to zero, since $P$ has slope
one there and all slopes on $[b,H+1/2]$ are at most one.
On $[0,b]$ the difference increases, since $h+1/2\ge b$ and
$P$ is increasing after $b$. Thus $F$ is first concave and then
convex, allowing either part to be empty. We have $F(H)=F'(H)=0$.
If $F'(0)\le0$, then $F'\le0$ throughout. Otherwise
$e(1/2)>1/2$ and monotonicity together with \eqref{contact} gives
\[
 F(0)=2\int_b^{1/2} e(t)\,dt-(1/2-b)\ge0 .
\]
The convex part is nonnegative by the tangent at $H$, and the
concave part is nonnegative by its endpoint values.
This proves admissibility. Equality holds in Cauchy's inequality,
so \eqref{opt} follows. It also shows uniqueness of the maximizing
profile, since any maximizer must have $f$ proportional to $P^{-2}$.

\subsection*{Truncating a profile}
For any fixed $e\in\mathcal A_b$, keep only the image of
$\epsilon\le h\le M$ under $t=e(h)$ with fixed $M>2$ and small
$\epsilon>0$. Reverting to the notation of Section~\ref{lattice},
we have $A=M-\epsilon$ and $D(G)=S(M-G)-S(M)$.
In \eqref{double} the slack is at least $S(M)$. If
$b_* =1/2-w\to b$, the slack in \eqref{endpoint} is
\[
 S(\epsilon)+w-2S(\epsilon+b_*)+S(M)\ge S(M)/2
\]
once $\epsilon$ is sufficiently small for the chosen $M$ and $q$ is
sufficiently large. These fixed truncations thus satisfy
Lemma~\ref{adaptive}. This argument applies also when \eqref{tail}
holds with equality on infinitely many intervals.

\section{The transition at small parameters}\label{dual}
We determine the expansion in Theorem~\ref{transition} by a
second optimization. This one controls the part of the density
near $t=0$.

\subsection*{Linear inequalities for the density}
Extend $m$ from \eqref{curve} by zero beyond 1. Put
$K_z(t)=\max(0,\min(t,z-t))$ for $t,z>0$. We claim that
\begin{equation}\label{triangle}
 \int_0^\infty K_z(t)m(t)\,dt\le z/2\qquad(z>0).
\end{equation}
Indeed, let $h=e^{-1}(z)$ and $H=e^{-1}(z/2)$, interpreting the
inverse as zero at arguments at least one. The integral equals
$2S(H)-S(h)+z(H-h)$. By \eqref{tail} and the supporting line of
the convex function $S$ at $H$,
\[
 2S(H)-S(h)\le2S(H)-2S(h+1/2)\le z(h+1/2-H).
\]
When $H=0$, the slope $-z/2\le-1$ is still a supporting slope.
The inequalities \eqref{triangle} are preserved by
$m(t)\mapsto c\,m(ct)$ for every $c>0$.

\subsection*{An extremal density on the half-line}
Put $p_0=\log 2$, $D(v)=\exp((v-e^v)/2)$ and
\[
 B(v)=\sum_{j\in\mathbb Z}D(v+jp_0),\qquad
 m_*(t)=\frac{B(\log t)^2}{2C^2t}.
\]
Unfolding the square and setting $t=e^v$ gives
\[
 \int_0^{p_0}B(v)^2\,dv
 =\sum_{j\in\mathbb Z}\int_0^\infty
       2^{j/2}e^{-(1+2^j)t/2}\,dt=C^2.
\]
In the convention $\widehat D(\xi)=\int_{\mathbb R}D(v)e^{-i\xi v}\,dv$,
substitution gives
\[
 \widehat D(\xi)=2^{1/2-i\xi}\Gamma(1/2-i\xi),\qquad
 \widehat B(k)=p_0^{-1}\widehat D(2\pi k/p_0).
\]
Thus $\widehat B(0)=\sqrt{2\pi}/p_0$. By Parseval's identity and
$|\Gamma(1/2+it)|^2=\pi/\cosh(\pi t)$,
\[
 \frac{C^2}{4}=\frac{p_0}{4}\sum_{k\in\mathbb Z}|\widehat B(k)|^2
 =\frac{\pi}{\log4}
 \left(1+2\sum_{k\ge1}\frac{1}{\cosh(2\pi^2 k/p_0)}\right)
 >\frac{\pi}{\log4}.
\]
The bound $1/\cosh t\le2e^{-t}$ for $t>0$ gives a geometric tail.
In particular $C^2/4=2.26618007091748\ldots$, exceeding
$\pi/\log4$ by $3.8874\ldots\times10^{-12}$.

Every interval $[z/2,z]$ has $m_*$-mass $1/2$, so
\eqref{triangle} is an equality for $m_*$ by $m_*(2t)=m_*(t)/2$.
Unfolding once more gives
\begin{equation}\label{halfmoment}
 \sqrt2\int_0^\infty e^{-t/2}\sqrt{m_*(t)}\,dt=C .
\end{equation}

\begin{lemma}\label{sharpdual}
For every nonnegative density $m$ satisfying \eqref{triangle},
the left side of \eqref{halfmoment} with $m_*$ replaced by $m$
is at most $C$.
\end{lemma}
\begin{proof}
Write $R_0(t)=\sqrt t\,e^{-t/2}/B(\log t)$. We exhibit a
nonnegative function $\lambda$ with
\[
 R_0(t)=\int_0^\infty K_z(t)\lambda(z)\,dz,\qquad
 \lambda(z)=\sum_{j\ge0}4^j R_0''(2^jz).
\]
First observe that $R_0''(t)<0$ on $(0,2]$ and $R_0''(t)>0$ on
$[4,\infty)$. In fact, with $B$ and its derivatives evaluated at
$\log t$,
\[
 \frac{t^2R_0''(t)}{R_0(t)}
 =\frac{t^2-2t-1}{4}+t\frac{B'}B-\frac{B''}B
        +2\left(\frac{B'}B\right)^2 .
\]
Put $\omega=2\pi/p_0$ and $a=e^{-\pi\omega/2}$. The preceding
Gamma identity gives
\[
 \frac{|\widehat B(j)|}{\widehat B(0)}
 =\frac1{\sqrt{\cosh(\pi\omega j)}}\le\sqrt2\,a^{|j|}.
\]
For orders $0\le k\le2$ the nonconstant terms of the differentiated
series, divided by $\widehat B(0)$, have absolute sum at most
\[
 2\sqrt2\sum_{j\ge1}(j\omega)^k a^j
 \le 2\sqrt2\,\omega^2\frac{a(1+a)}{(1-a)^3}<0.00016.
\]
Thus $|B'|/B,|B''|/B<0.0002$, which gives the asserted signs.

By definition $\sum_{j\in\mathbb Z} R_0(2^jz)=1$.
The sum can be differentiated twice on compact subintervals of
$(0,\infty)$ by geometric decay at zero and exponential decay at
infinity. Thus for $z\le4$ the series for $\lambda$ equals
$-\sum_{j<0}4^jR_0''(2^jz)\ge0$, and for $z\ge4$ its original
terms are nonnegative. The proposed integral representation follows
by differentiating twice in $t$. Indeed the second derivative of
the integral is $\lambda(t)-4\lambda(2t)=R_0''(t)$, and both sides
of the representation tend to zero at infinity. The differentiations
are valid by splitting at $z=t,2t$ and using exponential decay at
infinity.

Tonelli's theorem and \eqref{triangle} now give
$\int R_0 m\le\int R_0 m_*$.
Since $R_0(t)\sqrt{m_*(t)}=e^{-t/2}/(\sqrt2 C)$,
the tangent inequality for the square root proves the lemma.
\end{proof}

\subsection*{Evaluation of the envelope}
Denote the integral including $\sqrt2$ in \eqref{curve} by $I_m(a)$.
For $a>0$ use $(1-t)^{-1}\ge1+t$ and set $z=2at$.
Lemma~\ref{sharpdual} applied to $m(z/(2a))/(2a)$ gives
\[
 I_m(a)\le Ce^{-a}/\sqrt{2a}.
\]
Choose $a_*>0$ by $Ce^{-a_*}/\sqrt{2a_*}=\tau$.
Then $\mathcal C(\tau)\le\tau(a_*+1)$.
For the reverse asymptotic use the single density
$m(t)=2a_* m_*(2a_*t)$ on $(0,1)$.
It defines an admissible profile by inversion of $h=\int_t^1m$,
since $e(h+1/2)=e(h)/2$.
For bounded $u$ and $a_*\to\infty$ we have uniformly
\[
 I_m(a_*+u)\sim -I_m'(a_*+u)\sim \tau e^{-u}.
\]
Indeed set $z=2a_*t$, extract $\exp(-a_*-u)$ and use
\eqref{halfmoment}. Both integrands after scaling are dominated by
a fixed multiple of $z^{-1/2}e^{-z/4}$, since the additional
$(1-t)^{-1}$ in the derivative is absorbed by the exponential.
By strict convexity the minimizing argument is $a_*+o(1)$.
As $a_*=s/2-(\log s)/2+\log C+o(1)$, this proves the claimed
expansion without interchanging a supremum and an infimum.

\section{Pointwise bounds at prescribed endpoints}\label{passage}
\subsection*{Passage from the measure to the exponent}
For a fixed truncated density take $\nu_p=\exp\{-a/(1-t_p)\}$
with $a\ge0$. By \eqref{pnt}, \eqref{diff} and \eqref{expansion},
writing $I_{\rm tr}(a)=\sqrt2\int e^{-a/(1-t)}\sqrt{m(t)}\,dt$, we have
\[
 2J/R=I_{\rm tr}(a)+o(1),\qquad
 \frac{\E\log A'}{R\ell}=\frac{\E\log B'}{R\ell}
              =-I_{\rm tr}'(a)+o(1).
\]
The variances of the logarithms are $O(R\ell^2)=o(R^2)$.
For $\tau\to\infty$ take $a=0$. For $\tau\to\tau_0\in(0,\infty)$
use any fixed untruncated profile in \eqref{curve}. As $m$ is bounded below near $1$, its integral
$I_\infty$ has $-I_\infty'(0+)=\infty$ and $-I_\infty'(+\infty)=0$.
Thus the infimum for that profile is attained at the unique $a>0$
with $-I_\infty'(a)=\tau_0$. For every fixed truncation
$-I_{\rm tr}'(a)<\tau_0$. In either case, with probability $1-o(1)$,
both fractions are retained, $\max(A',B')\le y/20$ and
$\log(A'/B')=o(R)$. On the same event we may require
$\log(A'B')=(-2I_{\rm tr}'(a)+o(1))R\ell$. The tilt therefore contributes
$a\log(A'B')/\ell=(-2aI_{\rm tr}'(a)+o(1))R$. Combining \eqref{kernel}, \eqref{quotient},
\eqref{transfer} and Lemma~\ref{adaptive} yields
\[
 L_q(x)/R\ge I_{\rm tr}(a)-aI_{\rm tr}'(a)-o(1).
\]
Passing to the full profile gives the asserted minimum for finite
$\tau_0$ and the coefficient $\sqrt2\int_0^\infty\sqrt{-e'(h)}\,dh$
when $\tau\to\infty$.

Taking the supremum over the full profiles now gives \eqref{curve}
at positive finite $\tau_0$ and \eqref{opt} at infinity.
On compact subintervals of $(0,\infty)$ all minimizing arguments
are bounded uniformly by $\mathcal B(1/2)/\tau$, by comparison
with $a=0$. The envelope is therefore locally Lipschitz. It tends
to $\mathcal B(1/2)$ as $\tau\to\infty$ by taking the maximizing
profile in \eqref{opt} and letting its minimizing argument tend to
zero. In the case $\tau\to\infty$ with $b_*\to b$ arbitrary, apply
the same passage with $a=0$ to the optimum in $\mathcal A_b$.

\subsection*{The small range}
By Section~\ref{dual}, $\mathcal C(\tau)\sim\tau\log(1/\tau)$ as
$\tau\downarrow0$. It suffices here to recover this leading term.
Suppose $\tau\to0$ and $v/\ell\to\infty$. Fix $0<\epsilon<1/4$
and use \eqref{weight} with $m=1/(4\epsilon)$ on $0<t\le\epsilon$
and zero elsewhere. Here $\int m=1/4$, and we use \eqref{weight}
only to define the weights. Formula \eqref{pnt} still holds on
$0<t\le\epsilon$ by partial summation over $T<p\le T^{1/(1-\epsilon)}$,
since the functions used below have bounded variation for fixed
$\epsilon$. Since Lemma~\ref{adaptive} assumes $A>1$, we count the congruences
directly below.

On the support, $f_p^2\ll_\epsilon1/\ell$ and
$j_p/f_p^2\le1/(f_p\sqrt p)\ll_\epsilon R^{-1}$. Thus, under the
full product measure, \eqref{marginal} gives
$\Pr(p\mid a)=f_p^2\{1+O_\epsilon(1/\ell)\}$ uniformly in the tilts.
Since $\log p=\ell/(1-t_p)$, we obtain
\[
 \begin{aligned}
 \E\frac{\log a}T
 &=\frac12\sum_p\frac{(1-t_p)m(t_p)}p+O_\epsilon(1/\ell)
   =\frac18+O_\epsilon(1/\ell),\\
 \Var\left(\frac{\log a}T\right)
 &=\frac{\ell}{2T}\left\{\int_0^\epsilon\frac{m(t)}{1-t}\,dt
      +O_\epsilon(1/\ell)\right\}\ll_\epsilon\frac{\ell}T .
 \end{aligned}
\]
The second line follows by summing
$(\log p/T)^2\Pr(p\mid a)(1-\Pr(p\mid a))$ over the independent
prime coordinates and using $\Pr(p\mid a)\ll_\epsilon1/\ell$. The same estimates hold for $b,c,d$.
Retain the fractions whose two components are at most
$H=q^{1/8+\ell^{-1/2}}$. The normalized cutoff exceeds the mean by
at least $1/(2\sqrt\ell)$ for large $q$. Chebyshev's inequality and
a union bound over the four components give a loss of probability
$O_\epsilon(\ell^2/T)$.

Now $|\Scal|\le H^2$ and $ad,bc\le H^2<q$, so $C_q=0$.
If $q\mid adh+bck$ and $h\ge k$, then $h\ge q/(2H^2)$.
For fixed $z,z',k$ there is at most one such $h\le H_0<q$,
since $q\nmid ad$. Hence $b_h\le 4H^2/q$ for this term. Summing
over $k$ with $\sum_{k\le H_0}b_k\le2(1+\log H_0)$ and treating
$k>h$ symmetrically, we get
\[
 \frac{yE_q}{W}
 \le\frac{16yH^2(1+\log H_0)}q
   \frac{(\sum_{z\in\Scal}f(z))^2}{W}
 \ll Tq^{w-1/2+4/\sqrt\ell}=o(1).
\]
Here $(\sum_{\Scal} f)^2\le|\Scal|W$ by Cauchy's inequality and
$w=o(1)$.

By \eqref{pnt}, $J_0=\sum_p f_p/\sqrt p\sim R\sqrt{\epsilon/8}$.
Take $\nu_p=\nu=(1-2\epsilon)v/(2J_0\ell)$, so
$\nu\asymp_\epsilon\tau\to0$ and $\nu J_0\to\infty$.
By \eqref{diff} and the variance bounds in Section~\ref{s:measure},
\[
 \E\log A'\le(1+o(1))\frac{1-2\epsilon}{1-\epsilon}v,\qquad
 \Var(\log A')\ll_\epsilon\ell^2\nu J_0\ll_\epsilon v\ell=o(v^2),
\]
and likewise for $B'$. By symmetry $\log(A'/B')$ has mean zero.
The local second moment of $e_p-e'_p$ is $(4j_p+8j_p^2)/B_p$.
Thus
\[
 \frac{\sqrt{\Var(\log(A'/B'))}}{\nu J_0\log(1/\nu)}
 \ll_\epsilon \frac{\ell}{\sqrt{\nu J_0}\log(1/\nu)}=o(1).
\]
Indeed, for $v\le T^{1/4}$
use $\log(1/\nu)\gg\ell$, and otherwise use
$\sqrt{\nu J_0}\gg_\epsilon T^{1/8}/\sqrt\ell$.
Also $\sum k_p=(4+o(1))\nu J_0$ with probability $1-o(1)$ by
\eqref{expansion} and $\Var(\sum k_p)\ll\nu J_0$.

Consequently, on an event of probability $1-o(1)$ both fractions
are retained, $\max(A',B')\le y/20$ and the exponent in
\eqref{transfer} is $(4+o(1))\nu J_0\log(1/\nu)$.
Since $\Gcal\ge W$, this gives
$\log(y\Dcal/W)\ge(4-o(1))\nu J_0\log(1/\nu)\to\infty$.
Thus $\Dcal>E_q$, and \eqref{kernel} and \eqref{quotient} yield
\[
 L_q(x)\ge(2-o(1))\nu J_0\log(1/\nu)
 =(1-2\epsilon+o(1))\frac{v}{\ell}\log(1/\tau).
\]
Here $\log(1/\nu)=\log(1/\tau)+O_\epsilon(1)$. Taking the lower
limit after division by $(v/\ell)\log(1/\tau)$, we may now let
$\epsilon\downarrow0$.

It remains to consider $v=O(\ell)$. Here
$R\mathcal C(\tau)\sim v/2$. On the long side, \eqref{eq:all} gives
$\Sq\gg\sqrt q\,\ell$ since $I(v/\ell)$ is bounded below on
each fixed compact interval. This covers $y=2$ as well.
On the short side set
\[
 K_2=\lfloor T^{1/4}\rfloor,\qquad
 D_0=\left(\prod_{p\le\sqrt T}p\right)^{K_2}=q^{o(1)} .
\]
Use the resonator $\sum_{d\mid D_0}\chi(d)$. Since $(y+1)D_0<q$,
\eqref{eq:orth} gives only equalities in the first moment against
the squared resonator. Dividing by the number of divisors of $D_0$
gives
\[
 \Delta_q^-(y)\ge\sum_{\substack{h\le y\\ h\mid D_0}}
 \prod_{p^j\parallel h}\left(1-\frac{j}{K_2+1}\right).
\]
Indeed the product is the proportion of divisors $d$ with $hd\mid D_0$.
For $v\to\infty$ let $k=\lceil 3v/\ell\rceil+1=O(1)$ and
$Z=y^{1/k}\le T^{1/3}$. Products of $k$ distinct primes in
$(Z/2,Z]$ give $\gg_k y/v^k$ distinct terms, each of weight $1-o(1)$.
Thus $L_q(x)\ge v/2-O(\log v)$. For bounded integral $y$ all terms
$h\le y$ have weight $1-o(1)$, giving the same required leading
bound $L_q(x)\ge (1-o(1))v/2$.

All limiting statements are uniform in the asserted sense. Indeed
from any sequence one may pass to subsequences where $w$ and $\tau$
have limits in $[0,1/2]$ and $[0,\infty]$, respectively, and where
$v/\ell$ is bounded or tends to infinity. In the bounded case
we may further suppose that $v$ is bounded or tends to infinity.
The relevant fixed truncations
are chosen after taking the limits of the parameters. Continuity of $\mathcal B$ and
$\mathcal C$ at finite positive arguments and the limiting estimates
above finish the proofs of Theorems~\ref{thm:each} and \ref{transition}.

\begin{remark}
Two short endpoints illustrate the restrictions in
Theorems~\ref{thm:variable} and~\ref{transition}.
For fixed $x=y$ we have $v=\log x$, $s=\ell+r-2\log v$ and
$\log s=r+o(1)$. The expansion of the envelope gives
\[
 R\mathcal C(\tau)=\frac v2+
 \frac v\ell\{1+\log C-\log v+o(1)\}.
\]
At $x=2$ the constant in braces is positive, whereas
$L_q(2)\le v/2$. Thus the stronger estimate
$L_q(x)\ge R\mathcal C(\tau)-o(v/\ell)$ already fails at $x=2$.
At $x=5/2$ one has $L_q(x)\le\log2-v/2<v/2$.
Extending either the relative bound of Theorem~\ref{transition}
or \eqref{eq:variable} at $\lambda=0$ to this fixed real endpoint
would give $L_q(x)\ge v/2-o(1)$, a contradiction.

Even for real $x\to\infty$, the relative loss in \eqref{eq:variable}
cannot be reduced to $O(1/r)$ throughout its range. Take $\lambda=0$
and $x=\lfloor\sqrt r\rfloor+1/2$, so $u=q/x$ and $v=\log x$.
Here $2a=\ell_u+r_u+\log(2r_u)-2\log v$ and the main term is
\[
 \sqrt2\,\nu_u(1-\log\nu_u)\Lcal(u)
 =\frac{v(1+a)}{\ell_u}
 =\frac v2+O(vr/\ell)=\frac v2+o(1/x).
\]
On the other hand,
$L_q(x)\le \log\lfloor x\rfloor-v/2
=v/2+\log(1-1/(2x))\le v/2-1/(2x)$.
The relative loss is therefore $\gg 1/(\sqrt r\log r)$ for every
large prime. Since $a\sim\ell/2$, these endpoints lie outside
\eqref{average} for any fixed $B$.
\end{remark}

\section{The prime average}\label{avgsection}
\subsection*{A local optimization}
For $t>0$ define
\[
 H(t)=\log(1+t^2)+\frac{t^2}{1+t^2}\log\frac2{t^2},
 \qquad G(t)=\frac{t}{1+t^2}.
\]
The first is the entropy of the three probabilities proportional to
$1,t^2/2,t^2/2$. For each real $b$ choose $t=t(b)\in(0,1)$ by
\begin{equation}\label{station}
 1-t^2=e^{b/2}t\log(2/t^2).
\end{equation}
It maximizes $e^{b/2}G(t)-e^b H(t)/2$ on $(0,1)$. Indeed the derivative
has the sign of the left side minus the right side, and
$(1-t^2)/(t\log(2/t^2))$ decreases from infinity to zero since
$\log(2/t^2)>2(1-t^2)/(1+t^2)$.
Taking logarithms gives $\log(2/t^2)=b+O(\log(2b))$ for $b\ge1$.
Consequently both $e^b H(t(b))$ and $e^{b/2}G(t(b))$ equal
$1/b+O(\log(2b)/b^2)$ there. At $-\infty$ both decay exponentially.
For either of these functions $F$,
\begin{equation}\label{regconst}
 \lim_{M\to\infty}\left(\int_{-\infty}^M F(b)\,db-\log M\right)=K.
\end{equation}
In fact the derivative in $b$ of the maximized expression equals
$(e^{b/2}G-e^b H)/2$, and the expression tends to zero at both ends.
To evaluate the common limit, integrate $2G(t)\,d(e^{b/2})$ by
parts from $-\infty$ to $M$. The boundary term tends to zero. The
remaining integral, on substituting $z=\log(2/t^2)$ and using
\eqref{station}, is
\[
 \int_{\log2}^{\log(2/t(M)^2)}
 \left(1-\frac{8e^{-z}}{(1+2e^{-z})^2}\right)\frac{dz}{z},
\]
which proves \eqref{regconst}.

\subsection*{The support and its entropy}
Work first with a support budget $Z\to\infty$. Write
$T_0=\log Z$, $l=\log T_0$, $s=\log l$,
$P=T_0 l/s$, $D_Z=\sqrt{2T_0ls}$, and $a_0=\lp(D_Z/v)$.
It suffices here to have $a_0\le 2s^B+1$. Take
$\beta=\lfloor s a_0\rfloor/s$ and, at the primes with
$-s\le b_p=\log(p/P)\le ls$, set
\[
 g_p=\sqrt2 f_p=c\,t(b_p)e^{-\beta b_p/l}.
\]
Choose $c$ close to one by the condition
$\sum_p H(g_p)=T_0(1-s^{-3})$. The margin $T_0/s^3$ will suffice
for truncation while keeping the normalized entropy within $s^{-2}$
of $s$. For $\alpha\in[0,2s^B+3]$ put
\[
 \nu_p=e^{-\alpha\log p/l},\qquad
 J(\alpha)=\sqrt2\sum_p\frac{\nu_p G(g_p)}{\sqrt p},\qquad
 J_1(\alpha)=\sqrt2\sum_p\frac{\nu_p G(g_p)\log p}{\sqrt p}.
\]
\subsection*{Uniform estimates for the prime sums}
For $0.9\le c\le1.1$ and $0\le\alpha,\beta\le2s^B+3$, we have uniformly
\begin{align}
 \frac{s}{T_0}\sum_p H(g_p)
 &=c^2\{s+\Phi(\beta)\}+K
    +O_B\left(|c-1|+\frac1s\right),\label{entropynew}\\
 \frac{sl e^\alpha}{D_Z}J(\alpha)
 &=c\{s+\Phi((\alpha+\beta)/2)\}+K
    +O_B\left(|c-1|+\frac1s\right),\label{gainnew}\\
 \frac{s e^\alpha}{D_Z}J_1(\alpha)
 &=cs+O_B(\log s).\label{heightnew}
\end{align}
To estimate the remainders, write $t=t(b)$, $L=\log(2/t^2)$ and
let $h(b)=1/b$ for $b\ge1$, with $h(b)=0$ otherwise. For $0<d\le6/5$ put
\[
 U_H(b,d)=e^b H(dt)-d^2h(b),\qquad
 U_G(b,d)=e^{b/2}G(dt)-dh(b).
\]
For either remainder $U$ we claim
\[
 |U(b,d)|+|\partial_d U(b,d)|\ll
 \begin{cases}
 e^{b/2},& b<1,\\
 \log(2b)/b^2,& b\ge1.
 \end{cases}
\]
The first bound follows from boundedness of $H,G$ and their
derivatives on $[0,6/5]$, using their continuous extensions at zero.
For $b\ge1$, \eqref{station} gives $e^{b/2}t=(1-t^2)/L$, whence
\[
 \begin{aligned}
 \partial_d U_H&=
 \frac{2d(1-t^2)^2(L-2\log d)}{L^2(1+d^2t^2)^2}-\frac{2d}b,\\
 \partial_d U_G&=
 \frac{(1-t^2)(1-d^2t^2)}{L(1+d^2t^2)^2}-\frac1b .
 \end{aligned}
\]
Now $L=b+O(\log(2b))$, $t\ll e^{-b/2}/b$ and $d|\log d|$ is
bounded. This proves the derivative bounds even as $d\downarrow0$.
Since both remainders vanish at $d=0$, integration proves the claim.

Take $d=ce^{-\beta b/l}$ on $-s\le b\le ls$, so $d\le6/5$ for
large $s$. With $g=dt(b)$ write
\[
 N_H(b)=e^bH(g),\qquad N_G(b)=e^{-\alpha b/l}e^{b/2}G(g).
\]
The left sides of \eqref{entropynew} and \eqref{gainnew} are exactly
\[
 l\sum_p\frac{N_H(b_p)}p,\qquad
 e^{-\alpha(s-\log s)/l}\,l\sum_p\frac{N_G(b_p)}p .
\]
For \eqref{heightnew} insert $(\log p)/l$ in the second sum.
Both numerators are $O(1)$ for $b<1$ and $O(1/b)$ for $b\ge1$.
Their derivatives are bounded as well. Indeed, logarithmic
differentiation of \eqref{station} gives
\[
 \frac{t'}t=-\frac12\left(\frac{1+t^2}{1-t^2}-\frac2L\right)^{-1}
   =O(1),
\]
since the expression in parentheses is positive and tends to $1$
and $+\infty$ at $t=0$ and $1$, respectively. Hence $g'/g=O_B(1)$,
and $|gH'(g)|\le2H(g)$ and $|gG'(g)|\le G(g)$ in our range.

Since $p\ge T_0/s$, partial summation with the classical prime
number theorem replaces each sum by its integral against $dp/\log p$
with error $O_B((ls)^4e^{-c_1\sqrt l})$ for some $c_1>0$.
Indeed the factors multiplying $1/p$ have supremum and total
variation $O_B((ls)^3)$ including the endpoints.
Using $\log p=l+s-\log s+b$, the resulting integrals are
\[
 \int_{-s}^{ls}\frac{N_H(b)}{1+b/l}\,db,\qquad
 \int_{-s}^{ls}\frac{N_G(b)}{1+b/l}\,db,\qquad
 \int_{-s}^{ls}N_G(b)\,db
\]
up to $O_B((1+s^B)s^2/l)$. In fact the change of denominator
and the removal of $e^{-\alpha(s-\log s)/l}$ cost
$O_B((1+s^B)s/l)$ in relative terms, and the integrals are $O(s)$.

To retain the dependence on $c$, put
\[
 \mathcal U(c)=\int_{\mathbb R}U_G(b,c)\,db,\qquad
 \mathcal V(c)=\int_{\mathbb R}U_H(b,c)\,db .
\]
By \eqref{regconst}, $\mathcal U(1)=\mathcal V(1)=K$. Both functions
have bounded first derivatives on $[0.9,1.1]$ by the bounds above.
For $U=U_H,U_G$ take $\xi=0,\alpha$, respectively. On $[-s,ls]$,
\[
 |d-c|\ll\beta |b|/l,\qquad
 \left|\frac{e^{-\xi b/l}}{1+b/l}-1\right|\ll(1+\xi)|b|/l .
\]
The bounds for $U,\partial_dU$ therefore give
\[
 \int_{-s}^{ls}\frac{e^{-\xi b/l}U(b,ce^{-\beta b/l})}{1+b/l}\,db
 =\int_{\mathbb R}U(b,c)\,db
 +O_B\left(\frac{(1+s^B)\log^2(2ls)}l+e^{-s/2}
                         +\frac{\log(2ls)}{ls}\right).
\]
The last two terms bound the omitted tails. As $l=e^s$, this error
is $o_B(s^{-4})$. Replacing either integral on the right by $K$
costs $O(|c-1|)$.

For $0\le z\le2s^B+3$, the substitution $b=lt$ gives
\[
 \begin{aligned}
 &\int_1^{ls}\frac{e^{-2zb/l}}{1+b/l}\frac{db}b-s-\Phi(z)\\
 &\qquad=\log(1+1/l)+\int_0^{1/l}\frac{1-e^{-2zt}}{t(1+t)}\,dt
       -\int_s^\infty\frac{e^{-2zt}}{t(1+t)}\,dt .
 \end{aligned}
\]
The absolute value is at most $(1+2z)/l+1/s$. Taking $z=\beta$
and $z=(\alpha+\beta)/2$ proves \eqref{entropynew} and
\eqref{gainnew}. Removing the factor $(1+b/l)^{-1}$ changes the
main term in the gain integral by
\[
 c\int_1^{ls}\frac{e^{-(\alpha+\beta)b/l}}{l+b}\,db
 \le c\log\frac{1+s}{1+1/l}\le 1.1\log(1+s).
\]
The integral of the remainder stays bounded. Splitting the defining
integral for $\Phi(z)$ at $1/(1+z)$ and $1$ gives
$|\Phi(z)|\ll\log(2+z)$. This proves \eqref{heightnew}.

\subsection*{Normalization and truncation}
In \eqref{entropynew} the choices $c=1\pm C_B(\log s)/s$ bracket
the prescribed value $s-s^{-2}$ for sufficiently large $C_B$.
Throughout $[0.9,1.1]$ we have $g_p\le1.1e^{\beta s/l}<\sqrt2$,
so $H$ is strictly increasing there as a function of $c$.
The unique solution in this interval therefore satisfies
\[
 c^2=\frac{s-s^{-2}-K+O_B((\log s)/s)}{s+\Phi(\beta)} .
\]
Expanding the square root gives
\begin{equation}\label{normalnew}
 c=1-\frac{\Phi(\beta)+K}{2s}
      +O_B\left(\frac{(\log s)^2}{s^2}\right).
\end{equation}

Retain the fractions with $f(z)^2\ge W/Z$. There are at most
$Z$ such fractions since $\sum_z f(z)^2=W$. With
$j_p=\nu_p f_p/\sqrt p$, the exact marginal \eqref{marginal} gives
\[
 \Pr(e_p\ne0)-\frac{g_p^2}{1+g_p^2}
 =\frac{2j_p(1-g_p^2+j_p)}{B_p(1+g_p^2)}=O(j_p).
\]
The difference can have either sign. Since
$0\le\log(f_p^{-2})\ll_B ls$ and $\sum_p j_p\ll J(0)$, we have
\[
 \E\log(W/f(z)^2)=\sum_p H(g_p)+O_B(lsJ(0)),\qquad
 \Var\bigl(\log(W/f(z)^2)\bigr)\ll_B T_0ls .
\]
Indeed the random summands are independent, nonnegative and
$O_B(ls)$, so their second moments are at most $O_B(ls)$ times
their means. By \eqref{gainnew} the shift in the expectation is
$O_B(lsJ(0))=o(T_0/s^3)$. Thus the distance from the mean to the
discarding threshold $T_0$ is at least $T_0/(2s^3)$. Chebyshev's
inequality and a union bound give
\[
 \Pr\big(f(z)^2<W/Z\ \text{or}\ f(z')^2<W/Z\big)
 \ll_B \frac{T_0ls}{(T_0/s^3)^2}=\frac{ls^7}{T_0}=o(1).
\]

\subsection*{Matching the prescribed endpoint}
Take $\alpha=0$ if $J_1(0)\le(1-T_0^{-1/12})v$, and otherwise
choose $\alpha$ to have $J_1(\alpha)=(1-T_0^{-1/12})v$.
By \eqref{heightnew} and \eqref{normalnew},
$J_1(\alpha)=D_Ze^{-\alpha}(1+O_B(\log s/s))$.
For fixed $\beta,c$, the exact sum gives
\[
 J_1'(\alpha)=-\frac{\sqrt2}{l}\sum_p
   \frac{\nu_pG(g_p)(\log p)^2}{\sqrt p}<0 .
\]
At $\alpha=2s^B+3$ we have $J_1(\alpha)\le(e^{-2}+o(1))v$ since
$a_0\le2s^B+1$. Thus the required choice exists. In the first
case $a_0=O_B((\log s)/s)$. In the second,
$\alpha=\log(D_Z/v)+O_B((\log s)/s)$, and taking the positive
part preserves this bound since $\alpha>0$. Hence in both cases
\eqref{gainnew} and \eqref{heightnew} give
\[
 \alpha=a_0+O_B(\log s/s),\qquad
 J(\alpha)\asymp J_1(\alpha)/l=T_0^{1/2+o(1)}.
\]
Here $f_p$ need not tend to
zero, so we expand only in $j_p$ and retain the factor
$1+g_p^2=1+2f_p^2$. In particular,
\[
 B_p=1+g_p^2+4j_p+2j_p^2,\qquad
 J(\alpha)=2\sum_p\frac{j_p}{1+g_p^2}\asymp\sum_p j_p .
\]
By the product formula for $\Gcal$ and \eqref{diff},
\[
 \begin{aligned}
 \log(\Gcal/W)&=2J(\alpha)+O\Big(\sum_p j_p^2\Big),\\
 \E\log A'=\E\log B'&=J_1(\alpha)+O\Big(\sum_p j_p^2\log p\Big).
 \end{aligned}
\]
Both errors are $O(ls)$ since $j_p^2\ll1/p$ and
$\sum_{p\le Pe^{ls}}(\log p)/p\ll ls$. For $X_p=v_p(A')\le2$,
\[
 \Var X_p\le \E X_p^2\le 2\E X_p
  =\frac{4j_p(1+j_p)}{B_p}\le8j_p.
\]
For this choice of $\alpha$ write $J=J(\alpha)$ and $J_1=J_1(\alpha)$.
Independence and $\log p\ll ls$ give
$\Var(\log A')\ll(ls)^2J$, and similarly for $B'$.
By Chebyshev's inequality, outside an event of probability $O(J^{-1/3})$
both logarithms differ from $J_1$ by $O(lsJ^{2/3})$.
Since $lJ\asymp J_1\le(1-T_0^{-1/12})v$ and $J\gg T_0^{1/3}$,
\[
 \frac{lsJ^{2/3}}{vT_0^{-1/12}}\ll sT_0^{-1/36}=o(1).
\]
Since $vT_0^{-1/12}\to\infty$, we have $\max(A',B')\le y/20$
on this event of high probability. Intersecting with the event
that both fractions are retained, we obtain with probability $1-o(1)$
\[
 |\log(A'/B')|\ll lsJ^{2/3},\qquad
 \log(A'B')=2J_1+O(lsJ^{2/3}).
\]
As $\sum_p k_p\log(1/\nu_p)=\alpha\log(A'B')/l$, taking logarithms
in \eqref{transfer} and using the expansion of $\log(\Gcal/W)$ gives
\[
 \tfrac12\log(y\Dcal/W)
 \ge J+\frac{\alpha J_1}{l}
       -O\bigl(1+ls+(l+\alpha)sJ^{2/3}\bigr).
\]
We need the error before expanding $J$ in Section~\ref{critical}.
Since $J\gg T_0^{1/3}$, $l=\log T_0$ and $\alpha\ll_B 1+s^B$,
\[
 \frac{1+ls+(l+\alpha)sJ^{2/3}}{J/s^4}
 =\frac{s^4+ls^5}J+(l+\alpha)s^5J^{-1/3}=o_B(1).
\]
For $\alpha>0$ we have $v\asymp lJ$ and
$\alpha(v-J_1)/l\ll_B(1+s^B)JT_0^{-1/12}=o_B(J/s^4)$.
For $\alpha=0$ this term vanishes. Hence
\[
 \tfrac12\log(y\Dcal/W)\ge J+\alpha v/l-o_B(J/s^4).
\]

\subsection*{The second-order term}
By \eqref{gainnew}, \eqref{normalnew} and
$|c-1|\ll_B(\log s)/s$,
\[
 \frac{lJ}{D_Ze^{-\alpha}}=
 1+\frac{2\Phi((\alpha+\beta)/2)-\Phi(\beta)+K}{2s}
   +O_B\left(\frac{(\log s)^2}{s^2}\right).
\]
For $x,y\ge0$, the defining integral gives
$|\Phi(x)-\Phi(y)|\le-\Phi(|x-y|)$. Splitting it at $1/h$ gives
\[
 -\Phi(h)\le 2h\log(1+1/h)+\log(1+h)
   \ll h\log(2/h)\qquad(0<h\le1/2).
\]
Since $|\beta-a_0|\le1/s$ and $|\alpha-a_0|\ll_B(\log s)/s$,
replacing both arguments of $\Phi$ by $a_0$ costs
$O_B((\log s)^2/s)$ in the numerator. Thus, uniformly down to $a_0=0$,
\[
 lJ=D_Ze^{-\alpha}\left\{1+\frac{\Phi(a_0)+K}{2s}
              +O_B\left(\frac{(\log s)^2}{s^2}\right)\right\}.
\]
For the leading term we use the exact minimum
\[
 D_Ze^{-\alpha}+\alpha v
 \ge\min_{x\ge0}(D_Ze^{-x}+xv)
 =D_Ze^{-a_0}+a_0v=\min(v,D_Z)(1+a_0).
\]
Only in the remaining terms do we substitute
$D_Ze^{-\alpha}=\min(v,D_Z)\{1+O_B((\log s)/s)\}$.
As $|\Phi(a_0)|\ll_B\log s$, the resulting error is
$O_B(\min(v,D_Z)(\log s)^2/s^2)$ before division by $l$,
with no factor $1+a_0$. Hence
\begin{equation}\label{avdiag}
 \tfrac12\log(y\Dcal/W)
 \ge \frac{\min(v,D_Z)}l
 \left\{1+a_0+\frac{\Phi(a_0)+K}{2s}
                -C_B\frac{(\log s)^2}{s^2}\right\}.
\end{equation}

\begin{proof}[Proof of \eqref{average} in Theorem~\ref{thm:variable}]
Cover $X$ by dyadic intervals $Y<X\le2Y$ meeting $[\sqrt Q,2Q]$.
For each interval and integer $0\le j\le\lfloor\log Q/\log 2\rfloor$ use
\[
 h_Q=\log Q/(\log_2 Q)^{2/3},\qquad Z=Y2^{-j}e^{-2h_Q}.
\]
Skip a pair if $\log Z<\log Q/\sqrt{\log_2Q}$. Use all grid points
$\beta\in s^{-1}\mathbb Z\cap[0,\exp(s^{1/3})]$ for which a
normalization $c$ in $[0.9,1.1]$ exists. Throughout this grid
\[
 \beta s/l\le s\exp(s^{1/3}-s)=o(1),\qquad
 g_p\le 1.1\exp(\beta s/l)<\sqrt2.
\]
Since $H$ is strictly increasing on $(0,\sqrt2)$, the normalization
is unique whenever it exists. Thus $Y,j,\beta$ determine the support
and weights independently of $q,x,\alpha$. For each fixed $B$,
all grid points with $\beta\le 2s^B+1$ are included for large $Q$
by the bracketing argument preceding \eqref{normalnew}.

Each component is squarefree with primes at most
$P e^{ls}=\exp(o(\log Q))<Q$, so all components are units and
their logarithms are at most $\exp(O(ls))$. The bound on the
logarithms in Lemma~\ref{lem:bad} is unnecessary here. With
$H_0=\lfloor Q/2\rfloor$ fixed, each nonzero $ad-bc$ or $adh+bck$
has at most $\exp(O(ls))$ distinct prime divisors in $[Q,2Q]$.
Using $E_q\le E_q^*$ and $(\sum_{\Scal} f)^2\le ZW$ gives
\[
 \sum_q(C_q+E_q^*)\ll ZW\exp(O(ls)).
\]
Discard primes with $C_q>W$ or $E_q^*>WY/Q$. Their number is
\[
 \ll Z(1+Q/Y)\exp(O(ls))\ll Q2^{-j}\exp(-2h_Q+O(ls)).
\]
Let $\mathcal E_\lambda(Q)$ be the union of the discarded sets
over $Y,\beta$ and $j\ge\lfloor\lambda\log Q/\log2\rfloor$.
These sets are nested. There are $O(\log Q)$ choices of $Y$,
the grid size is $\exp(o(h_Q))$, and
$\sum_{j\ge\lfloor\lambda\log Q/\log2\rfloor}2^{-j}\le4Q^{-\lambda}$.
Since $ls=o(h_Q)$, this proves \eqref{eq:exception} uniformly in
$\lambda$.

For the given $X,\lambda$ choose $Y<X\le2Y$ and
$j=\lfloor\lambda\log Q/\log2\rfloor$. Then
$1/2\le(Y/X)Q^\lambda 2^{-j}\le2$, so
$\log Z=\log u-2h_Q+O(1)$. The lower bound on $\log u$ ensures
that this pair is used. Put $\rho=(\log_2 Q)^{-1/6}$. Since $h_Q/\log u\ll\rho$,
the ratios $T_0/\log u,l/\ell_u,s/r_u,D_Z/D_u$ are all
$1+O(\rho)$, and $s\sim r_u\sim\log_3 Q$. In particular
\[
 |a_0-a|\le|\log(D_Z/D_u)|\ll\rho,\qquad
 \frac{\min(v,D_Z)}{\min(v,D_u)}=1+O(\rho).
\]
Thus $a_0\le2s^B+1$ and $\beta=\lfloor sa_0\rfloor/s$ belongs
to the grid. After factoring out $\min(v,D_u)/\ell_u$, the preceding
modulus of continuity for $\Phi$ bounds the total change in the
leading and second-order terms of \eqref{avdiag} by
\[
 O_B\left((1+r_u^B)\rho+\frac{\rho\log(2/\rho)}{r_u}\right)
   =o_B(r_u^{-2}).
\]
This includes the change in the prefactor even if $v$ lies between
$D_Z$ and $D_u$. The remainder in braces is
$O_B((\log r_u)^2/r_u^2)$.

It remains to justify taking the quotient. Since
$\min(v,D_Z)/l=\sqrt{2T_0s/l}\,e^{-a_0}=T_0^{1/2+o(1)}$,
\eqref{avdiag} gives $\log(y\Dcal/W)\ge\min(v,D_Z)/l$
for large $Q$. Outside $\mathcal E_\lambda(Q)$ we have
\[
 \frac{C_q}{W}\le1,\qquad
 \frac{yE_q}{W}\le\frac{yY}{Q}=\frac{qY}{QX}\le2 .
\]
Hence $\Dcal-E_q\ge\Dcal/2$ for large $Q$. In particular
\eqref{mom} implies $\avg{|\mathcal R|^2}>0$.
Since $W+C_q\le 2W$, \eqref{kernel} and \eqref{quotient} give
$L_q(x)\ge\tfrac12\log(y\Dcal/W)-O(1)$. As $J\gg T_0^{1/3}$,
the bound before the second-order expansion gives
\begin{equation}\label{avfine}
 L_q(x)\ge J+\frac{\alpha v}l-o_B(J/s^4).
\end{equation}
Alternatively, the bounded loss is $o_B(\min(v,D_Z)/(ls^2))$.
Together with \eqref{avdiag} and the change of variables above,
this proves \eqref{average}.
\end{proof}

\begin{proof}[Proof of \eqref{eq:variable}]
Put $a=\log_+(D_u/v)$. Since $\nu_u=\min(1,v/D_u)$,
\[
 \sqrt2\,\nu_u(1-\log\nu_u)\mathcal L(u)
 =\frac{\min(v,D_u)}{\ell_u}(1+a).
\]
For $a\le r_u$ the claim follows from \eqref{average} with $B=1$,
since $\Phi(a)=O(\log(2+r_u))$.

For $a>r_u$ no exceptional primes are needed. Indeed,
$2\log Q/\sqrt{\log_2 Q}\le\log u\le T$ gives
$\ell_u=\ell+O(r)$ and $r_u\sim r$ uniformly. Since
$D_u\le\sqrt{2T\ell r}$,
\[
 \log(1/\tau)=a+\log\frac{\sqrt{T\ell}}{D_u}
 \ge a-\tfrac12\log(2r)\ge(1-o(1))(1+a).
\]
Thus $\tau\to0$ and $v=o(T)$. By Theorem~\ref{transition},
$\mathcal C(\tau)\sim\tau\log(1/\tau)$ and $R\tau=v/\ell$, so
\[
 L_q(x)\ge(1-o(1))\frac v\ell\log(1/\tau)
         \ge(1-o(1))\frac v{\ell_u}(1+a).
\]
This also covers bounded $v$ and leaves the nested sets unchanged.
\end{proof}

\begin{proof}[Proof of Theorem~\ref{thm:gal}]
The condition on $v$ implies $\tau\to\infty$, so
Theorem~\ref{thm:each} gives the first term. If
$\log u<2\log Q/\sqrt{\log_2Q}$, we have
$\mathcal L(u)\ll R\sqrt{r/\sqrt\ell}=o(R)$ by eventual
monotonicity. Otherwise $u\le q$ gives $z'=\min(1,v/D_u)\ge z$,
and $r_u=r+O(r/\ell)$. Since $-\log z'\le-\log z=O_t(1)$, we may apply
\eqref{average} with $B=1$. Its prefactor is $\sqrt2\,z'\Lcal(u)$,
and the remainder in braces is $O((\log r)^2/r^2)$.
Replacing $r_u$ by $r$ in the correction costs $O_t(1/(r\ell))$.
Now $\Phi(-\log z')\ge\Phi(-\log z)$. The function $F(a)=a(1-\log a)$
has $F'(1)=0$ and $F''(a)\le-1$ for $0<a\le1$.
Thus $F(z')-F(z)\ge(z'-z)^2/2$. The extra cost of replacing the
factor $z'$ multiplying the correction by $z$ is at most
$O_t((z'-z)/r)$, absorbed by this quadratic gain and $O_t(1/r^2)$
by completing the square. For $z=1$ we have $z'=1$.
This proves \eqref{eq:gal} with the same sets.
\end{proof}
\begin{proof}[Proof of Corollaries~\ref{cor:theta} and~\ref{cor:power}]
Take $t=\sqrt2$ in Theorem~\ref{thm:gal}. Then $z=1$ and $\Phi(0)=0$,
giving \eqref{eq:power}. For fixed $1/2\le\theta<1$, the choice
$x=q^\theta$ satisfies \eqref{eq:range} for all large $q$.
For fixed $0\le\lambda<\theta$ we have
\[
 \log(xQ^{-\lambda})=(\theta-\lambda)T+O(1),\qquad
 \Lcal(xQ^{-\lambda})=\sqrt{\theta-\lambda}\,\Lcal(q)
             \big(1+O_{\theta,\lambda}(1/\ell)\big).
\]
Since $R=o(\Lcal(q))$, the leading coefficient in the lower bound
\eqref{eq:power} is $\sqrt{2(\theta-\lambda)}$. This exceeds the coefficient in
\eqref{eq:oldtheta} precisely when $\lambda<2\theta-1$. For
$\lambda=1/2$ this means $\theta>3/4$, with equality of coefficients
at $\theta=3/4$.

At $\lambda=0$ the error $O_\theta(1/\ell)$ is $o(r^{-2})$.
This proves Corollary~\ref{cor:theta} on each dyadic interval.
To pass to primes up to $X_0$, count those below $\sqrt{X_0}$
trivially. On the remaining dyadic intervals $Q\ge\sqrt{X_0}/2$,
so \eqref{eq:exception} gives in total
$O(X_0\exp\{-\log X_0/(3(\log_2X_0)^{2/3})\})=o(\pi(X_0))$
exceptions.
\end{proof}

\subsection*{At an individual prime}
Put $u_j=\sum_{z\equiv j\bmod q}f(z)$, with $z\in\Scal$ and
$j$ running over nonzero residue classes. By \eqref{eq:orth},
\[
 C_q=\sum_j u_j^2-\sum_{z\in\Scal}f(z)^2,\qquad
 \avg{|\mathcal R|^2}=\tfrac12\sum_j(u_j-u_{-j})^2 .
\]
The diagonal alone cannot rule out cancellation between opposite
classes. For the weights yielding \eqref{avdiag}, it suffices at a
given prime that $C_q\ll W$ and $E_q\le\Dcal/2$. Indeed,
\eqref{mom} gives a numerator at least $\Dcal/2$ and a denominator
$\ll W$. Counting the prime divisors of each nonzero integer
separately does not establish these bounds prime by prime. The
pointwise analogue of the second entry in \eqref{eq:gal} for
$\lambda=0$ remains open in general.

\begin{remark}
The exponent $2/3$ in \eqref{eq:exception} can be replaced by any
fixed $\delta_0\in(1/2,1)$. Take $h_Q=\log Q/(\log_2Q)^{\delta_0}$
throughout the covering argument. The resulting relative error
$O((\log_2Q)^{1/2-\delta_0})$ in the change from $Z$ to $u$
still beats every fixed negative power of $r_u$. The sets may
depend on $\delta_0$.

A prime outside $\mathcal E_{\lambda_0}(Q)$ works simultaneously
for all $\lambda\in[\lambda_0,1]$.
If only the leading terms of \eqref{eq:gal} are required, we
can replace the saving $\log Q/(\log_2Q)^{2/3}$ in \eqref{eq:exception}
by any positive $h=o(\log Q/\log_3Q)$. To see this use the nested sets
at $\lambda'=\min(1,\lambda+h/\log Q)$. They have the required size
and are empty for $\lambda'=1$. If $\log u\le T/r$, then
$\sqrt2\,z(1-\log z)\Lcal(u)\le(\sqrt2+o(1))R$
by eventual monotonicity, so the first term alone suffices.
Otherwise $\log(XQ^{-\lambda'})=\log u+O(h)\sim\log u$ uniformly.
The relative change in $\Lcal$ is $O(hr/T)$, which is $o(1)$.
For $h=o(\log Q/(\log_3 Q)^2)$ this is $o(1/r)$, so the second-order
coefficient is unchanged. The quantitative remainder in
\eqref{eq:gal} is preserved if
$h\le\log Q\,(\log_4 Q)^2/(\log_3 Q)^3$.

\end{remark}

\section{The smoothness thresholds}\label{critical}
The relative estimate in Theorem~\ref{transition} loses the terms
that distinguish the cutoffs in Theorem~\ref{cut}. For each prime
we retain the second moment of the limiting density in the height
constraint. For the average we compute the quadratic term that
survives the cancellation in the entropy normalization.

\subsection*{Pointwise estimates with a moving support}
Let $s=2\log(1/\tau)\to\infty$ and $s\le r^B$. Then
$v=\sqrt{T\ell}\,e^{-s/2}=T^{1/2+o(1)}$.
Use
\[
 m(t)=s m_*(st)\quad(s^{-5}\le t\le 8\log s/s)
\]
and zero elsewhere. In the notation of Section~\ref{lattice},
$A\asymp\log s$. The increasing quantile satisfies
$t(G+1/2)=2t(G)$ up to the right endpoint, since each doubling
interval has mass $1/2$. Thus
\[
 D(G+1/2)-2D(G)=D(1/2)\ge s^{-5}/2 .
\]
At $w=0$ the second slack in Lemma~\ref{adaptive} is also $D(1/2)$,
by taking $G=A-1/2$. Since $D$ is $1$-Lipschitz,
\[
 B+w-2D(A-1/2+w)\ge D(1/2)-w\ge s^{-5}/2-w .
\]
As $w=T^{-1/2+o(1)}=o(s^{-5})$, both inequalities hold with
$\gamma=s^{-5}/4$ and the mesh of Section~\ref{lattice}.

Put $z_p=st_p$ and
\[
 J_0=\sum_p \frac{f_pe^{-z_p/2}}{\sqrt p},\qquad
 \overline{z^j}=J_0^{-1}\sum_p\frac{z_p^jf_pe^{-z_p/2}}{\sqrt p},
 \qquad \bar z=\overline{z^1}.
\]
By \eqref{halfmoment}, $\sqrt2\,e^{-z/2}\sqrt{m_*(z)}/C$ is a
probability density on the positive half-line. Its moments of
order $k=0,1,2,3$ are
\[
 \frac{\sqrt2}{C}\int_0^\infty z^k e^{-z/2}\sqrt{m_*(z)}\,dz
 =\frac{2^{k+1}k!}{C^2}
           \sum_{j\in\mathbb Z}\frac{2^{j/2}}{(1+2^j)^{k+1}},
\]
by inserting the series for $B(\log z)$ from Section~\ref{dual}
and integrating the nonnegative terms. Pairing $j$ with $-j$ shows
that the first moment equals the zeroth. The second moment is
$\mu_2>1$, since the density has positive variance. The series for
$C^2$ and $C^2\mu_2$ have tails $O(2^{-n/2})$ beyond $|j|\le n$.

Equations \eqref{pnt} and \eqref{weight} now give
\begin{equation}\label{critconst}
 \begin{aligned}
 2J_0&=\frac R{\sqrt s}\{C+O(s^{-2})\},&
 \bar z&=1+O(s^{-2}),\\
 \overline{z^2}&=\mu_2+O(s^{-2}),&
 \overline{z^3}&=O(1).
 \end{aligned}
\end{equation}
Indeed, the change $z=st$ restricts each integral to
$[s^{-4},8\log s]$. The omitted tails are $O(s^{-2})$ for each of
the four integrals since $m_*(z)\asymp z^{-1}$. On the retained
interval the factors in \eqref{pnt}, including $z^k$, have supremum
and total variation bounded by a fixed power of $s$, by smoothness
and periodicity of $B$. Thus the prime sum errors are smaller than
any fixed negative power of $s$.

For $1/2\le d_0\le1$ put
\[
 b_0=\frac{2J_0\ell}v,\qquad \nu=d_0/b_0,\qquad
 \nu_p=\nu e^{-z_p/2},\qquad J=\nu J_0 .
\]
Then $2J\ell=d_0v$, $J=T^{1/2+o(1)}$ and
\[
 \log b_0=\log\frac{C\sqrt{T\ell/s}}v+O(s^{-2})
 =\frac s2-\frac{\log s}2+\log C+O(s^{-2}).
\]
In particular $0<\nu<1$ eventually. The local errors arising from
$f_p^2+f_p/\sqrt p\ll s^5/\ell+1/R$ are smaller than any fixed
negative power of $s$. Uniformly in $d_0$, \eqref{diff} and
$\log p=\ell/(1-z_p/s)$ give
\[
 \frac{\mathbb E\log A'}v=\frac{\mathbb E\log B'}v
 =d_0\left(1+\frac1s+\frac{\mu_2}{s^2}+O(s^{-3})\right).
\]
Here we expanded $(1-z_p/s)^{-1}$ through the quadratic term.
The remainder is $O(z_p^3/s^3)$ since $z_p/s=o(1)$ uniformly,
and \eqref{critconst} bounds its mean. Choose
\[
 d_0=1-\frac1s+\frac{1-\mu_2}{s^2}-\frac{M_0}{s^3}
\]
with $M_0$ a sufficiently large fixed constant. This cancels both
the $s^{-1}$ and $s^{-2}$ terms in the height, giving
$\mathbb E\log A'=\mathbb E\log B'\le v(1-s^{-3})$ for large $s$.
Also $\E\sum k_p=4J(1+O(s^{-4}))$,
$\E\sum z_pk_p=4J(\bar z+O(s^{-4}))$.
The variance bounds of Section~\ref{s:measure} and \eqref{critconst}
give $O(\ell^2 J)$ for each logarithm and $O(J)$ for each count.
Intersect the retention event of Section~\ref{lattice} with the
event that the logarithms differ from their means by at most
$\ell J^{2/3}$ and the counts by at most $J^{2/3}$. Its probability
is $1-o(1)$ by Chebyshev's inequality. Since $2J\ell=d_0v$,
$J=T^{1/2+o(1)}$ and $s\le r^B$,
\[
 \ell J^{2/3}=o(v/s^3),\qquad s\ell J^{2/3}=o(J/s^2).
\]
Thus $\max(A',B')\le y/20$ on this event and
$|\log(A'/B')|\le2\ell J^{2/3}$. Using
$\log(1/\nu_p)=\log(1/\nu)+z_p/2$ and $\log(1/\nu)=O(s)$
in \eqref{expansion} and \eqref{transfer} yields
\[
 \log(y\Dcal/W)\ge4J\{1+\log(1/\nu)+\bar z/2\}-O(J/s^2).
\]
In particular $y\Dcal/W\to\infty$. Lemma~\ref{adaptive} gives
$C_q=o(W)$ and $yE_q=o(W)$, so $\Dcal>E_q$ and the quotient
has positive denominator. Put $L=\log(C\sqrt{T\ell/s}/v)$.
By \eqref{kernel}, \eqref{quotient} and \eqref{critconst},
\begin{equation}\label{criticalpoint}
 \begin{aligned}
 \frac{\ell}{v}L_q(x)
 &\ge d_0\{3/2+L-\log d_0\}-O(s^{-2})\\
 &\ge 1+L+\frac{\log s-2\log C-\mu_2}{2s}
           +\frac{(\mu_2-1)\log s}{2s^2}-O(s^{-2}).
 \end{aligned}
\end{equation}
Indeed $-d_0\log d_0=1/s+O(s^{-2})$, so the first main term equals
\[
 \frac32+L-\frac{1/2+L}{s}
         +\frac{(1-\mu_2)L}{s^2}+O(s^{-2}).
\]
Substituting $L=s/2-(\log s)/2+\log C$ gives the second line.
The term $\bar z/2$ from removing the tilt cancels the constant
loss in $d_0L$. The second moment determines the remaining
logarithmic gain of order $(\log s)/s^2$.

\subsection*{The almost-all-primes estimate}
Fix $0<\eta\le1$ and suppose $\sqrt T\le v\le\sqrt T\,\ell$.
Use the weights and the dyadic choice of $Z$ in
Section~\ref{avgsection} with $\lambda=1-\eta$. In the average
argument we use $T_0=\log Z$, $l=\log T_0$ and $s=\log l$.
Since $\log u=\eta T-v+O(1)$,
\[
 T_0=\eta T-v-2h_Q+O(1),\qquad
 \frac{T_0l}{\eta T\ell}=1+O_\eta(\ell^{-2/3}),\qquad
 s=r+O_\eta(1/\ell).
\]
In particular $l\le\ell$ and
\[
 2a_0=\max\{0,\log(2T_0ls/v^2)\}
 \le r+\log r+\log(2\eta)+O_\eta(\ell^{-2/3}).
\]
Thus $a_0\le s$ eventually, and $\log u$ and $a$ satisfy the
hypotheses of \eqref{average} with $B=2$. For each endpoint we use
the support attached to its triple $(Y,j,\beta)$ in
Section~\ref{avgsection}. The same set $\mathcal E_{1-\eta}(Q)$ works
for all these triples, and the subsequent choice of $\alpha$ leaves
the support unchanged. We use \eqref{avfine} before expanding the gain.

\subsection*{Cancellation in the normalization}
Write
\[
 \mathcal J=\frac{sl e^\alpha J}{D_Z},\qquad A=s+\Phi(a_0).
\]
First suppose $s/4\le a_0\le s$. Both $\beta$ and $(\alpha+\beta)/2$
are at least $s/5$. For $z\ge s/5$ the tail integral from $s$ to
infinity in the proof of \eqref{gainnew} is at most $e^{-2zs}/s$.
The error at the lower limit is $O((1+z)/l)$. Moreover
\[
 |\Phi'(z)|=2\int_0^\infty\frac{e^{-2zt}}{1+t}\,dt\le 1/z
 \qquad(z>0).
\]
In particular, the stated error at the lower limit and the tail
are both $o(s^{-4})$ here, since the two arguments are $O(s)$.
As $|\beta-a_0|\le 1/s$ and $|\alpha-a_0|\ll(\log s)/s$,
replacing either argument of $\Phi$ by $a_0$ costs $O((\log s)/s^2)$.
Keeping $\mathcal U(c),\mathcal V(c)$ in the proof of
\eqref{entropynew} and \eqref{gainnew} therefore gives
\[
 s-s^{-2}=c^2 A+\mathcal V(c)+O\left(\frac{\log s}{s^2}\right),
 \qquad
 \mathcal J=c A+\mathcal U(c)+O\left(\frac{\log s}{s^2}\right).
\]

The linear terms in $c-1$ cancel after squaring the gain. Indeed,
write $t=t(b)$ and $L=\log(2/t^2)$. By \eqref{station} and the
derivative formulas of Section~\ref{avgsection}, for all real $b$,
\[
 \partial_c U_H(b,c)-2c\,\partial_c U_G(b,c)
 =\frac{2c(1-t^2)}{L(1+c^2t^2)^2}
  \left((c^2-1)t^2-\frac{2(1-t^2)\log c}{L}\right).
\]
The subtracted terms involving $h(b)$ cancel identically.
For $0.9\le c\le1.1$ the right side is
$O(|c-1|e^{b/2})$ for $b<1$ and $O(|c-1|/b^2)$ for $b\ge1$,
by $(1-t^2)/L=e^{b/2}t$ and $t\ll e^{-b/2}/b$ in the latter range.
Write
\[
 F(c)=2c\mathcal U(c)-\mathcal V(c)-c^2K,\qquad
 D(c)=\mathcal V'(c)-2c\mathcal U'(c).
\]
Thus $D(1)=0$ and $F'(c)=2(\mathcal U(c)-cK)-D(c)$. In particular
$F(1)=F'(1)=0$. To evaluate $F''(1)$, put $E=e^{b/2}t$ and
\[
 I_*=\int_{\mathbb R}\frac{Et^2}{(1+t^2)^2}\,db,\qquad
 H_*=\int_{\mathbb R}\frac{E^2}{(1+t^2)^2}\,db .
\]
Differentiating the integrand of $D$ at $1$ and using $\mathcal U(1)=K$ gives
\[
 D'(1)=4(I_*-H_*),\qquad
 \mathcal U'(1)-K=\int_{\mathbb R}e^{b/2}\{tG'(t)-G(t)\}\,db=-2I_* .
\]
Indeed, the first two $c$-derivatives of the displayed integrand
for $D$ are $O(e^{b/2})$ for $b<1$ and $O(b^{-2})$ for $b\ge1$,
uniformly for $0.9\le c\le1.1$. Also
$e^{b/2}t^2G''(ct)\ll e^{b/2}t^3$ is integrable. Thus $D''$ and
$\mathcal U''$ are bounded, as is $F^{(3)}$. It follows that
\[
 F(c)=(2H_*-4I_*)(c-1)^2+O(|c-1|^3).
\]
Since $\mathcal U(1)=\mathcal V(1)=K$ and $D(1)=0$, we also have
$\mathcal U(c)^2-K\mathcal V(c)=O((c-1)^2)$.

Squaring the normalized gain and subtracting the entropy multiplied
by $A+K$ gives
\[
 \mathcal J^2-(A+K)(s-s^{-2})
 =A F(c)+\mathcal U(c)^2-K\mathcal V(c)+O((\log s)/s).
\]
In the present range $\Phi(\beta)=-\log s+O(1)$, so \eqref{normalnew}
gives $c-1=(\log s+O(1))/(2s)$. Since $A=s+O(\log s)$, division by
$s$ gives
\[
 \frac{\mathcal J^2}{s}=s+\Phi(a_0)+K
   +\left(\frac{H_*}{2}-I_*\right)\frac{(\log s)^2}{s^2}
   +O\left(\frac{\log s}{s^2}\right).
\]
Here the entropy margin contributes only $-(A+K)/s^3=O(s^{-2})$.
A margin of $T_0/s^2$ in the original entropy would instead cost
$1/s+O((\log s)/s^2)$.

\subsection*{The quadratic coefficient}
We show that $1/2+H_*/2-I_*=\kappa_*>3/8$. Integrate by parts in
\[
 I_*=2\int_{\mathbb R}\frac{t^3}{(1+t^2)^2}\,d(e^{b/2}),
 \qquad H_*=\int_{\mathbb R}G(t)^2\,d(e^b).
\]
Both boundary terms vanish, by \eqref{station} and the decay of
$t$ at $+\infty$. As $b$ increases, $h=t^2$ decreases from one
to zero. Using $e^{b/2}=(1-h)/(\sqrt h\log(2/h))$ gives
\[
 I_*=\int_0^1\frac{(1-h)(3-h)}{(1+h)^3\log(2/h)}\,dh,\qquad
 H_*=\int_0^1\frac{(1-h)^3}{h(1+h)^3\log^2(2/h)}\,dh .
\]
Put $z=(1-h)/(1+h)$ and $L(z)=\log(2(1+z)/(1-z))$. In the second
integral use $d(1/L(z))=-dL(z)/L(z)^2$ and integrate by parts once
more. The term $z^3/L(z)$ vanishes at both endpoints. We obtain
\[
 I_*=\int_0^1\frac{z(1+2z)}{(1+z)L(z)}\,dz,\qquad
 H_*=\int_0^1\frac{3z^2}{L(z)}\,dz .
\]
The difference $I_*-H_*/2$ equals $1/2-\kappa_*$ by the definition
following Theorem~\ref{cut}. Since $L(z)>2/3+2z$ on $[0,1)$,
\[
 \begin{aligned}
 \tfrac12-\kappa_*
 &<\int_0^1\frac{z(1-z)(3z+2)}{2(1+z)(2/3+2z)}\,dz\\
 &=\int_0^1\left(-\frac{3z}{4}+\frac54
                  -\frac{1}{2(3z+1)}-\frac{3}{4(z+1)}\right)dz\\
 &=\frac78-\frac{13}{12}\log 2<\frac18.
 \end{aligned}
\]
For the last inequality use
$\log 2>2(1/3+1/81+1/1215)>9/13$.

\subsection*{The lower endpoint}
By the integral representation following \eqref{average},
\[
 \Phi(z)=-\log(2z)-\gamma-\int_0^\infty e^{-t}
                \log(1+t/(2z))\,dt
        =-\log(2z)-\gamma-\frac1{2z}+O(z^{-2})\qquad(z\to\infty),
\]
where $0\le x-\log(1+x)\le x^2/2$ for $x\ge0$.
Since $\Phi$ decreases, it suffices to evaluate it at the upper
bound for $a_0$. Put $b=\log r+\log(2\eta)$ and take
$2z=r+b+O_\eta(\ell^{-2/3})$ at this bound. Then
\[
 \begin{aligned}
 -\log(2z)&=-\log r-\frac b r+\frac{b^2}{2r^2}
      +O_\eta\left(\frac{(\log r)^3}{r^3}\right),\\
 -\frac1{2z}&=-\frac1r+O_\eta\left(\frac{\log r}{r^2}\right).
 \end{aligned}
\]
Consequently
\[
 \Phi(a_0)\ge-\log r-\gamma-\frac{\log r+\log(2\eta)+1}{r}
        +\frac{(\log r)^2}{2r^2}-O_\eta\left(\frac{\log r}{r^2}\right).
\]
For $s/4\le a_0\le s$ the coefficient $1/2$ here combines with
$H_*/2-I_*$ from the squared gain to give $\kappa_*$.
If $0\le a_0<s/4$, the expansion of $lJ$ preceding \eqref{avdiag}
already gives
\[
 \frac{\mathcal J^2}{s}
 =s+\Phi(a_0)+K+O\left(\frac{(\log s)^2}s\right)
 \ge s-\log s-\gamma+K+\log 2-o(1),
\]
since $\Phi(a_0)\ge\Phi(s/4)$. This leaves a fixed positive margin.
As $s=r+O_\eta(1/\ell)$ and $r\ell^{-2/3}=o(r^{-2})$, both ranges give
\begin{equation}\label{criticalav}
 \begin{aligned}
 \frac{T_0l}{\eta T\ell}\frac{\mathcal J^2}{s}
 &\ge r-\log r+K-\gamma-\frac{\log r+\log(2\eta)+1}{r}\\
 &\qquad+\kappa_*\frac{(\log r)^2}{r^2}
              -O_\eta\left(\frac{\log r}{r^2}\right).
 \end{aligned}
\end{equation}

Put $Z_1=D_Z\mathcal J/(sv)>0$. Then $Z_1e^{-\alpha}=lJ/v$ and
$Z_1^2v^2=2T_0l\mathcal J^2/s$. Outside $\mathcal E_{1-\eta}(Q)$,
\eqref{avfine} and $J\ll v/l$ give
\begin{equation}\label{avlog}
 \frac{\ell}v L_q(x)
 \ge\frac{\ell}l\big(Z_1e^{-\alpha}+\alpha\big)-o_\eta(r^{-3})
 \ge 1+\log Z_1-o_\eta(r^{-3}).
\end{equation}
In the last step we first use $\ell/l\ge1$ on a positive expression
and then $z\ge1+\log z$ at $z=Z_1e^{-\alpha}$. In particular,
expanding the logarithm of the right side of \eqref{criticalav} gives
\[
 \frac{\ell}v L_q(x)\ge 1+\log\frac{\sqrt{2\eta T\ell r}}v
 +\frac{K-\gamma-\log r}{2r}-O_\eta\left(\frac{(\log r)^2}{r^2}\right).
\]
For the cutoff we keep the logarithm unexpanded.

\begin{proof}[Completion of Theorem~\ref{cut}]
Let $Y$ now denote the second argument of $\Psi$, including the
refinements stated after the theorem. The refinement parameters are
fixed throughout this comparison. In the two ranges treated so far, $\log Y=\ell+O(r)$ and
$\log v=\ell/2+O_B(r+r^B)$. Take
$\sigma=1-\log(v/2)/\log Y=1/2+O_B((r+r^B)/\ell)$.
Rankin's bound and partial summation over the primes yield
\[
 \log\prod_{p\le Y}(1-p^{-\sigma})^{-1}
 =\frac{Y^{1-\sigma}}{(1-\sigma)\log Y}\{1+O(1/\ell)\}
 =\frac v\ell\{1+O_{B,\eta}((r+r^B)/\ell)\}.
\]
Prime powers of exponent at least two contribute
$O(\sum_{n\le Y}n^{-2\sigma})\le\exp(O_{B,\eta}(r+r^B))$,
negligible here. It follows that
\[
 \frac\ell v\log\frac{\Psi(y,Y)}{\sqrt y}
 \le1+\log\frac{2\sqrt Y}v+O_{B,\eta}((r+r^B)^2/\ell).
\]
Since $V/\sqrt y=\Sq/\sqrt x$, it remains to compare this bound
with the lower bounds for $(\ell/v)L_q(x)$.

For the pointwise assertion return to $s=2\log(1/\tau)$.
Take $0\le\delta<\mu_2-1$ fixed, allowing $\delta=0$ for
\eqref{cutone}. With $L=\log(C\sqrt{T\ell/s}/v)$ we have
\[
 1+\log\frac{2\sqrt Y}v
 =1+L+\frac{\log s-2\log C-\mu_2}{2s}+
                \frac{\delta\log s}{2s^2}.
\]
The margin in \eqref{criticalpoint} is
$(\mu_2-1-\delta)(\log s)/(2s^2)-O(s^{-2})$. It is positive
and dominates the Rankin error, which is $o_B(s^{-2})$ since
$s\le r^B$ and $\ell=e^r$. This proves \eqref{cutone} and its
stated refinement.

For the average, take any fixed $\xi<\kappa_*$ as the coefficient
in \eqref{cuttwo}, in particular $\xi=3/8$. When
$\sqrt T\le v\le\sqrt T\,\ell$, \eqref{criticalav} gives
\[
 \frac{Z_1^2v^2}{4Y}
 =\frac{(T_0l/(\eta T\ell))\,\mathcal J^2/s}{2Y/(\eta T\ell)}
 \ge 1+\frac{(\kappa_*-\xi)(\log r)^2}{2r^2\,\{2Y/(\eta T\ell)\}}
\]
for large $Q$, since the remainder in \eqref{criticalav} is
$o_\eta((\log r)^2/r^2)$. As $2Y/(\eta T\ell)\sim r$,
\[
 \log Z_1-\log\frac{2\sqrt Y}{v}
 =\frac12\log\frac{Z_1^2v^2}{4Y}
 \gg_{\eta,\xi}\frac{(\log r)^2}{r^3}.
\]
This absorbs the error in \eqref{avlog} and the Rankin error
$O_\eta(r^4/\ell)$ with $B=2$. Thus $V\ge\Psi(y,Y)$.

For $\sqrt T\,\ell\le v\le T/2$ keep this value of $Y$ and take
$\sigma=1/2-1/\ell$. The logarithm of the same Euler product is
$O_\eta(\sqrt{Tr/\ell})=o(v/\ell)$, so
$\Psi(y,Y)=o(\sqrt y)$. Odd-character orthogonality gives
$\Sq^2\ge\lfloor x\rfloor$ since two positive integers at most
$x\le q/2$ cannot sum to the odd prime $q$. Thus
$V/\sqrt y\ge\sqrt{\lfloor x\rfloor/x}$, which proves \eqref{cuttwo}
on the remaining interval.

For the pointwise extension following Theorem~\ref{cut}, let $Y$ be
the cutoff in \eqref{cutone}, with the optional term
$\delta(\log s)/s^2$ in the exponent and with $s$ replaced by $r$.
If $\tau\to0$, then $s=2\log(1/\tau)\le r$ since $v\ge\sqrt T$.
The logarithmic derivative of the cutoff with respect to $s$ at
fixed $q$ is $-1/s+O_\delta((\log s)/s^2)<0$ for large $s$.
Thus \eqref{cutone} and its refinement with $B=1$ imply the claim.
If $\tau$ is bounded below by a positive constant, use
$\sigma=1/2-1/\ell$. Now the logarithm of the product is
$O(\sqrt{T/(\ell r)})=o(v/\ell)$, so the same second moment
suffices. These alternatives cover every sequence by passage
to a subsequence.
\end{proof}

\subsection*{The cutoff at a fixed transition point}
For completeness, suppose $\tau\to\tau_0\in(0,\infty)$ and
fix $0<\epsilon<1$. For all sufficiently large primes,
\[
 V\ge\Psi\left(y,\frac{(1-\epsilon)v^2}{4e^2}
                  \exp\{2\mathcal C(\tau_0)/\tau_0\}\right).
\]
In fact this choice of $Y$ has $\log Y=\ell+O_{\tau_0,\epsilon}(r)$.
The same Rankin estimate gives
\[
 \frac\ell v\log\frac{\Psi(y,Y)}{\sqrt y}
 \le\frac{\mathcal C(\tau_0)}{\tau_0}
       +\frac12\log(1-\epsilon)+o(1).
\]
Apply Theorem~\ref{transition}, using $v/\ell=\tau R$ and
continuity of the envelope. This also gives a fully explicit
cutoff if one replaces $\mathcal C(\tau_0)$ by the minimum in
\eqref{curve} for any one admissible profile.


\begin{thebibliography}{99}

\bibitem{BGGK}
J.~Bober, L.~Goldmakher, A.~Granville and D.~Koukoulopoulos,
\emph{The frequency and the structure of large character sums},
J. Eur. Math. Soc. \textbf{20} (2018), 1759--1818.
\doiurl{10.4171/JEMS/799}.

\bibitem{BT}
R.~de la Bret\`eche and G.~Tenenbaum,
\emph{Sommes de G\'al et applications},
Proc. Lond. Math. Soc. (3) \textbf{119} (2019), 104--134.
Corrected version, \arx{1804.01629v8}.

\bibitem{Bujold}
C.~Bujold, \emph{Long large character sums},
Mathematika \textbf{68} (2022), 15--50. \arx{2005.11386v1}.

\bibitem{DW}
Z.~Dong and B.~Wei, \emph{On large values of $|\zeta(\sigma+it)|$},
\arx{2110.04278}.

\bibitem{DWWZ}
Z.~Dong, R.~Wang, W.~Wang and H.~Zhang,
\emph{Large values of quadratic character sums revisited},
\arx{2512.24147} (2025).

\bibitem{DWWZZ}
Z.~Dong, R.~Wang, W.~Wang, H.~Zhang and S.~Zhao,
\emph{Large values of quadratic character sums},
\arx{2608.15773} (2026).

\bibitem{GS}
A.~Granville and K.~Soundararajan, \emph{Large character sums},
J. Amer. Math. Soc. \textbf{14} (2001), 365--397.
\arx{math/9903196}.

\bibitem{Harper}
A.~J.~Harper, \emph{A note on character sums over short moving intervals},
J. Inst. Math. Jussieu \textbf{24} (2025), 1395--1427.
\arx{2203.09448}.

\bibitem{HB}
D.~R.~Heath-Brown, \emph{Artin's conjecture for primitive roots},
Quart. J. Math. Oxford Ser. (2) \textbf{37} (1986), 27--38.
\doiurl{10.1093/qmath/37.1.27}.

\bibitem{HT}
A.~Hildebrand and G.~Tenenbaum, \emph{On integers free of large prime factors},
Trans. Amer. Math. Soc. \textbf{296} (1986), 265--290.
\doiurl{10.1090/S0002-9947-1986-0837811-1}.

\bibitem{Hough}
B.~Hough, \emph{The resonance method for large character sums},
Mathematika \textbf{59} (2013), 87--118. \arx{1109.1786v1}.

\bibitem{Munsch}
M.~Munsch, \emph{The maximum size of short character sums},
Ramanujan J. \textbf{53} (2020), 27--38. \arx{1805.07163v1}.

\bibitem{Sound}
K.~Soundararajan, \emph{Extreme values of zeta and $L$-functions},
Math. Ann. \textbf{342} (2008), 467--486. \arx{0708.3990}.

\end{thebibliography}
\end{document}